\documentclass{article}
\usepackage[a4paper,margin=1.5cm]{geometry}
\usepackage{graphicx,float,caption,booktabs,amsmath,amsfonts,amssymb,siunitx,algorithm,algpseudocode,xcolor,hyperref,listings,amsthm}
\usepackage[backend=biber,style=numeric,sorting=nyt,maxbibnames=99,giveninits=true,doi=true,url=false,isbn=false,eprint=true]{biblatex}
\usepackage{bbm}
\usepackage{tikz}
\usepackage{pgfplots}
\usepackage{authblk} 
\usepackage{pgfplots}
\pgfplotsset{compat=1.18}
\usepackage{multirow}
\definecolor{color1}{rgb}{0.22,0.45,0.70}
\definecolor{color2}{rgb}{0.9,0.17,0.31}
\definecolor{color3}{rgb}{0.8,0.25,0.33}
\definecolor{blue2}{rgb}{0.2,0.2,0.7}
\definecolor{green2}{rgb}{0.13,0.7,0.67}
\definecolor{green3}{rgb}{0.3,0.6,0.4}
\definecolor{mygray}{gray}{0.90}
\definecolor{mylightgray}{gray}{0.90}
\definecolor{darkpurple}{rgb}{0.4,0.0,0.4}
\usetikzlibrary{calc,fit,decorations.markings,backgrounds,chains,positioning,arrows,shapes.geometric, arrows.meta}
\usepackage[toc]{appendix}

\newcommand{\bl}[1]{\textcolor{color1}{#1}}

\newcommand{\eps}{\varepsilon}

\newtheorem{theorem}{Theorem}[section]

\newtheorem{corollary}[theorem]{Corollary}
\theoremstyle{definition}
\newtheorem{definition}[theorem]{Definition}
\newtheorem{proposition}[theorem]{Proposition}
 
\newtheorem{remark}[theorem]{Remark}
\definecolor{primary}{RGB}{179,209,255}
\definecolor{secondary}{RGB}{255,224,178}
\definecolor{darkblue}{RGB}{0,0,139}
\definecolor{darkgreen}{RGB}{0,100,0}
\definecolor{layerone}{HTML}{7A3E9D}
\newcommand\blfootnote[1]{\begingroup\renewcommand\thefootnote{}\footnotetext{#1}\endgroup}
\renewenvironment{abstract}%
  {\par\small\begin{list}{}{\setlength\leftmargin{3pc}\setlength\rightmargin{3pc}}%
   \item[]\textsc{Abstract.}\ \ignorespaces}%
  {\end{list}}
\hypersetup{pdftitle={Quantitative ultrasound imaging in layered media with a random microstructure},
            pdfauthor={Sofia Casabiell, Josselin Garnier, Laure Giovangigli, Pierre Millien, Emile Parolin}}

\begin{document}
\begin{center}
  {\large\bfseries QUANTITATIVE ULTRASOUND IMAGING IN LAYERED MEDIA\\[2pt] WITH A RANDOM MICROSTRUCTURE\par}
  \vspace{1.2em}
  {\scshape Sofia Casabiell$^{1}$, Josselin Garnier$^{1}$, Laure Giovangigli$^{2}$, Pierre Millien$^{3}$, and Emile Parolin$^{4}$\par}
\end{center}
\vspace{0.6em}
\blfootnote{\textit{E-mail address:} sofia.suarez-casabiell@polytechnique.edu}
\blfootnote{$^{1}$CMAP, CNRS, \'Ecole polytechnique, Institut Polytechnique de Paris, 91120 Palaiseau, France}
\blfootnote{$^{2}$POEMS, CNRS, Inria, ENSTA, Institut Polytechnique de Paris, 91120 Palaiseau, France}
\blfootnote{$^{3}$Institut Langevin, ESPCI Paris, PSL University, CNRS, 1 rue Jussieu, 75005 Paris, France}
\blfootnote{$^{4}$Sorbonne Universit\'e, Universit\'e Paris Cit\'e, CNRS, INRIA, Laboratoire Jacques-Louis Lions (LJLL), EPC ALPINES, F-75005 Paris, France}

\begin{abstract}
We address the quantitative reconstruction of the effective acoustic parameters of a two-layer medium with a random microstructure  from ultrasound backscattering measurements: the effective sound speed of each layer and the position of the interface separating them. 
This extends the effective speed of sound estimator introduced in [J.~Garnier et al., Inverse Probl.\ Imaging 23 (2026), 186] to a more complex geometry that models the presence of an unknown tissue layer between the ultrasound probe and the region of interest,  as is the case in abdominal liver imaging.  The analysis relies on the study of backpropagation-type imaging functions  in a high-frequency \emph{paraxial} asymptotic regime that corresponds to the applications.  In particular, refraction effects are accounted for in the second layer \emph{via} the use of an exact two-layer medium Green function.  We study the \emph{point spread function} of the imaging system and we quantify the effects on the image of a mismatch between the actual effective propagation parameters in the medium and the ones used in the backpropagation imaging functions: displacement, defocusing and contrast loss.  We show that the correct parameters maximize local contrast and give a sequential algorithm for the estimation.  
The strategy is validated on realistic numerical simulations in large multiscale random media.
\end{abstract}
 
\vspace{0.3cm}


\section{Introduction}
 
\paragraph{Scientific context}
Ultrasound imaging is one of the most widely used medical imaging
modalities: it is non-invasive, relatively inexpensive, portable,
and capable of producing real-time images of soft tissues.  A probe emits ultrasonic waves to insonify a specific organ,  and the variations of acoustic properties in the medium produce a backscattered field, which is measured on the probe. The image is obtained by a \emph{backpropagation} algorithm.  
These algorithms require  \emph{a priori} knowledge of the effective local speed of sound in the medium to produce faithful images.  On most commercial devices, the image reconstruction algorithm treats the medium as homogeneous.  In some specific application cases the mismatch between the actual speed of sound map and the homogeneous model used for the imaging algorithm can lead to a loss of resolution, defocusing or aberrations in the reconstructed images. These effects become more pronounced with depth, especially in
abdominal imaging, where the wave propagates through several tissue
layers before reaching deeper organs such as the liver or the bladder.

The difficulty in refining this backpropagation homogeneous model is that the geometry and the acoustic properties of the different tissue layers are unknown.  
Recovering \emph{in situ} the speed of sound map from the acoustic measurements is the main objective of \emph{quantitative ultrasound} (QUS) imaging.  
Moreover,  the speed of sound can also be used as a biomarker, \emph{i.e.} a quantitative indicator for the pathological state of a tissue~\cite{burgio2019ultrasonic}.   In particular,  the case of liver imaging is  interesting as the speed of sound in the liver is an indicator of steatosis~\cite{stahli2023cute},  but the liver stands behind a layer of fat tissue with different speed of sound, making liver imaging prone to the artefacts mentioned above.  We refer to the review~\cite{Cloutier2021QUSPrimer} for a comprehensive overview of the topic of quantitative ultrasound imaging.  
Since disease processes change the speed of sound by only a few percent, an accuracy better than $1\%$ is required for the estimates to be of quantitative use; in fatty liver, for instance, the speed of sound decreases by about $12$~m/s per grade of steatosis~\cite{Robinson1991}. Over the last years,  the team of M. Fink and A. Aubry has developed new criteria to quantify the quality of the image~\cite{lambert2020reflection, lambert2020distortion}. They have shown, using clever focusing sequences, that the optimisation of these criteria can be used to recover the average (over the depth) speed of sound in the medium~\cite{bureau2025reflection}.

Biological tissues are multiscale media: the speed of sound varies at the macroscopic scale of the organs (several centimetres), while each tissue contains many subwavelength scatterers (a few microns in size), with several hundreds located within a single acoustic resolution cell. The macroscopic scale governs the travel times of the waves, whereas the microscopic scale generates the speckle observed in the image. This separation of scales makes stochastic homogenization a natural tool to describe the measurements. In~\cite{articlequentin},  using high order stochastic homogenization techniques  to model the measurements in medical ultrasound imaging~\cite{
articlequentin1},  the authors have described the mathematical mechanism behind the estimators introduced in~\cite{bureau2025reflection}. They have shown that, for a random medium with a stationary distribution of subwavelength scatterers,  the image inherits the stationarity properties of the medium, allowing extraction of statistical properties on the image from only one realization of the medium.  However,  the model is designed to describe media with homogeneous effective acoustic properties and the proposed
algorithm only reconstructs a single propagation speed. \\
 
A natural question is to deal with more complex geometries of media,  with non-homogeneous effective parameters.  Keeping in mind the application case of liver imaging,  we study the estimation of the effective speed of sound in the liver through another tissue layer (for example a layer of fat). In this paper, we propose an extension and adaptation of the method proposed in~\cite{bureau2025reflection} to the case of a bi-layered medium: we aim at recovering the effective speed in each layer and the position of the interface. 
Contrary to the homogeneous case, the waves are reflected and refracted at the interface, so that the travel times depend on the distance traveled in each layer and on the bending of the wavefronts. To account for refraction, the backpropagation is performed with the Green function of a two-layer medium, which includes the reflection and transmission coefficients at the interface, instead of the free-space Green function.
 
\paragraph{Related work }
 
Quantitative speed of sound reconstruction has been an active area of research. A wide range of approaches, suited to different types of applications (seismic,  medical,  radar \ldots) have been developed in the recent years.  Full waveform inversion (FWI), introduced in seismic imaging~\cite{lailly1983seismic,tarantola1984inversion}, is a nonlinear data-fitting procedure which aims to minimize the quadratic misfit between recorded and modeled wave signals; we refer to the reviews~\cite{virieux2009overview,virieux2017introduction,operto2023extending}.
FWI has been investigated for ultrasound tomography with full-aperture measurements, which include transmitted waves~\cite{guasch2020full,lucka2022high,faucher2023quantitative}.
In the pulse-echo configuration considered here, with a single linear probe, transmitted waves are not recorded, and the misfit function built from reflection data only is strongly nonconvex with respect to the background speeds (cycle skipping)~\cite{virieux2009overview}.  
Using reduced order models (ROM) for the full-waveform inversion ~\cite{borcea2024data,borcea2022reduced,borcea2025reduced},  speed of sound maps and interface reconstructions were obtained in the context of seismic imaging.  
Green function reconstruction  for random fluctuating media was obtained from a rich set of measurements coming from internal sources~\cite{moscoso2024correlation}. 
 
In the medical ultrasound community,  speed of sound estimation in layered media has recently attracted attention, motivated in particular by liver imaging through the abdominal wall.  
In~\cite{heriard2023refraction}, the refraction of plane waves at the interfaces is exploited in an angular framework to estimate local speeds of sound in layered media, with in vivo validation on the liver; see also~\cite{ali2022local} for a ray-based approach. More recently, the quality of wave focusing has been used as an intrinsic guide star to reconstruct the speed-of-sound landscape from reflection data with matrix imaging~\cite{heriard2026physics}.
These approaches are mainly experimental and algorithmic; here, we provide a mathematical analysis of a focusing-based estimator in a two-layer random medium.
 
In  a setting closer to our work,  wave-based imaging in media containing deterministic interfaces and
small random fluctuations has been studied in~\cite{borceaCoherentInterferometryLayered,borceaFilteringDeterministicLayers}. These works investigate the
stability of imaging in randomly layered environments and the
separation of coherent arrivals from clutter generated by random
fluctuations. The objective considered here is different: we seek to
recover the macroscopic parameters of the layered effective medium
itself from the focusing properties of the reflection data.

\paragraph{Contributions}
The main contribution is the extension of the homogeneous estimator introduced in~\cite{articlequentin} to  a two-layer geometry.
More precisely, the medium considered in this work has a
two-scale structure. At the macroscopic scale, it consists of two
layers separated by an interface. At the microscopic scale, each layer
contains numerous small randomly distributed scatterers. The layered
background governs the leading-order propagation times and refraction
of the waves, whereas the small-scale fluctuations generate the speckle
observed in the reconstructed image. The unknown macroscopic parameters $p^\star$
are the effective sound speeds \(c_1^\star\) and \(c_2^\star\) in the
two layers and the true interface position \(d^\star\).
 
A direct extension of the method of~\cite{articlequentin}, which is based on optimizing the speckle variance on the image based on travel time estimations is not possible because different parameters can give identical travel times.  
In the paper we introduce a sequential algorithm for the estimation of the parameters. The idea is to separate the contribution of the interface from the contribution of the micro-structure.  We show that it is possible to recover the information about the first layer ($c_1^\star$ and $d^\star$) from the interface contribution (Theorem~\ref{thm:interface} and Proposition~\ref{prop:focusing_c1}).
We then consider a point-like reflector located in the second layer. Using asymptotic expansions of the phase of the layered Green function through the interface (Theorem~\ref{thm:psf-D2}), we compute its image, namely the point spread function, and the position of the focal spot, i.e.\ the point where the modulus of this image is maximal, as a function of the mismatch between the model and the actual effective speeds of sound in the medium (Corollary~\ref{cor:mapping}). We then provide a focusing criterion (Proposition \ref{prop:estimation-c2}) for the speed of sound in the second layer and track the error propagation in  the estimator for the second layer.  We provide numerical illustration done on realistic data sets in large multiscale media using state of the art two level domain decomposition methods.  
 
\paragraph{Structure of the paper}
 
We start by presenting a model for a random multiscale medium mimicking the acoustic behavior of two layers of soft tissues (section~\ref{sec:bilayer}).  Then we use stochastic homogenization methods to define the effective parameters and get an asymptotic integral representation of the measurements.  The inverse problem is formulated in terms of those effective parameters  (section~\ref{sec:homogenized-problem}).  After defining the different imaging functionals (section~\ref{sec:imaging-functionals}) we introduce a paraxial asymptotic regime (section~\ref{sec:paraxial}) and analyse the contribution of the interface (section~\ref{sec:interfacecontrib}) as well as the point spread function in the second layer (section~\ref{sec:PSFsecondlayer}).  Then we adapt the virtual guide star principle from \cite{articlequentin} to our settings and show that the amplitude of the point spread function is accessible in the speckle part of the image via the local variance.  In section~\ref{sec:algorithm} we give a practical algorithm to sequentially identify the effective speed of sound in each layer and the position of the interface.  Section~\ref{sec:numerical} is dedicated to numerical experiments with realistic set of data obtained from simulation of wave propagation in  large random multiscale media.

\section{Presentation of the Bi-layer model}\label{sec:bilayer}
We start by describing the bi-layer random micro-structured multiscale medium.
 
\begin{figure}[H] 
  \centering 
  \pgfplotsset{colormap={mycolormap}{color(0)=(violet) color(50)=(red) color(100)=(yellow)}} 
  \begin{tikzpicture}[scale=1] 
    \clip (3,3.5) rectangle +(-6,-7); 
    \fill[fill=white!10, even odd rule] 
    plot [smooth cycle, tension=0.4] 
    coordinates {(-1.5,-2.2) (1.5, -2.2) (1.5,2.2) (-1.5,2.2)} (3,3.5) 
    rectangle + (-6,-7); plot [smooth cycle, tension=0.4] 
    coordinates {(-1.5,-2.2) (1.5,-2.2) (1.5,2.2) (-1.5,2.2)}; 
    \begin{scope} 
      \clip 
      plot [smooth cycle, tension=0.4] 
      coordinates {(-1.5,-2.2) (1.5,-2.2) (1.5,2.2) (-1.5,2.2)}; 
      \fill[pink!55] (-3,-3) rectangle (3,1.4); 
      \fill[green!10] (-3,1.4) rectangle (3,3); 
      \node at (0,0) {\includegraphics[scale=0.08]{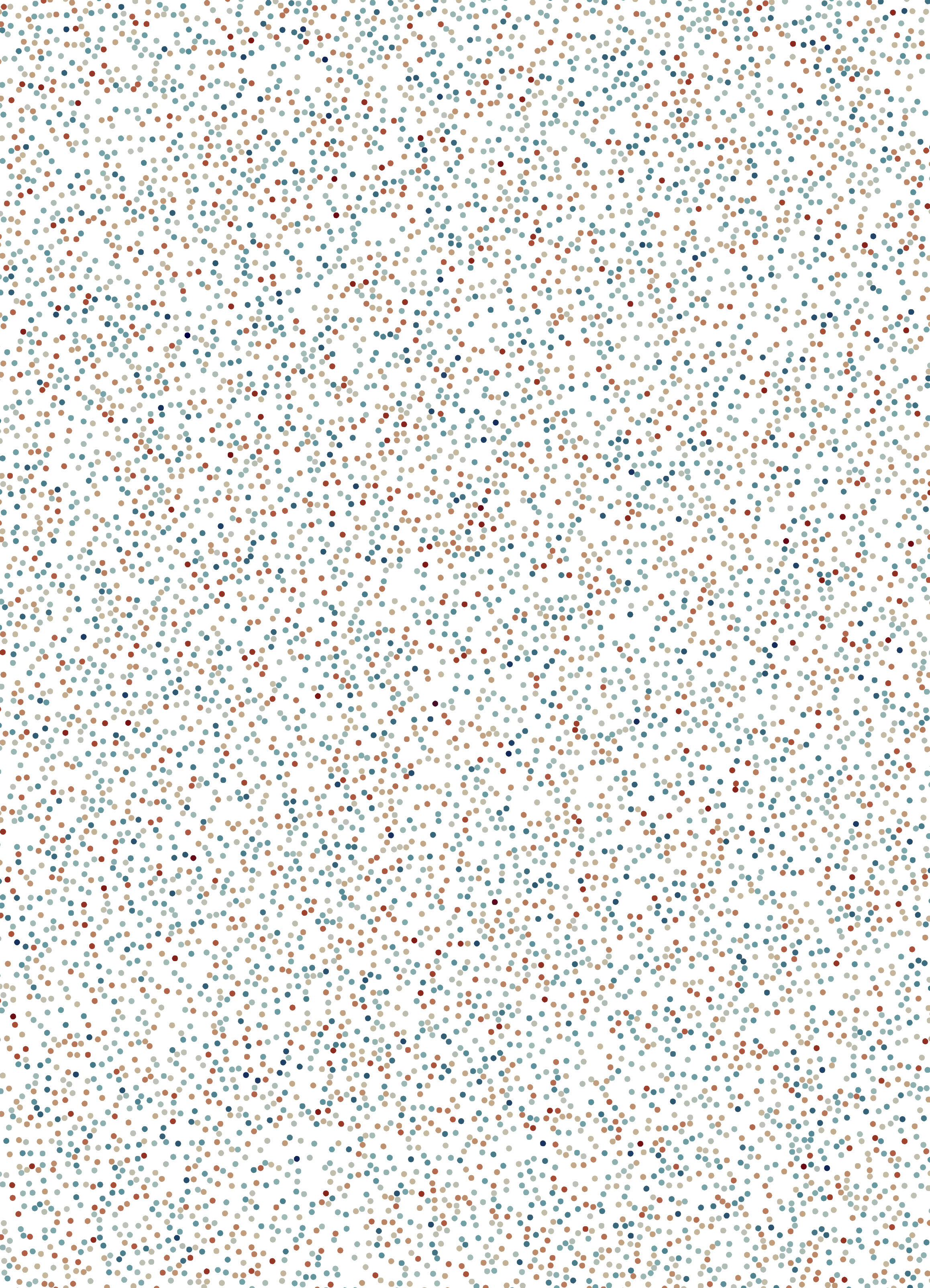}}; 
      \draw[dashed, thick, black!75] (-1.7, 1.4) -- (2.1, 1.4); 
    \end{scope} 
    \draw[color=orange!80!white, fill=orange!30!white, step=0.2, xshift=0.2cm, yshift=0.2cm] (-1.2,3) 
    grid (0.8,3.2) rectangle (-1.2,3); 
    \node at (1.3,3.3) {\footnotesize\textcolor{orange}{$\mathcal{P}$}}; 
    \node[below right] at (1.67,1.7) {\footnotesize\textcolor{ black!80}{$\Sigma^\star$}};
 
      \draw[line width=.1mm, {|[scale=0.5]}-{|[scale=0.5]}, color=color1] (-1.8, 0.2) -- (-1.8, 0.25); 
      \draw[line width=.1mm,{|[scale=0.5]}-{|[scale=0.5]}, color=color1] (-1.8, 0.2) -- (-1.8, 0.25); 
      \node[left] at (-2.0,0.35) {\footnotesize\color{color1}{$\varepsilon$}};
       \draw[line width=.3mm,{[sep]||}-to, color=orange] (-0.5, 3.15)--(-0.5,2.65); 
       \node at (-1, 2.9) {\footnotesize\textcolor{orange}{$u^{\mathrm i}$}}; 
       \draw[line width=.3mm,color=color1] ([shift=(83:1)]0.6, 1.7) arc(83:97:1); 
       \draw[line width=.3mm,color=color1] ([shift=(75:1.1)]0.6, 1.7) arc(75:105:1.1); 
       \draw[line width=.3mm,color=color1] ([shift=(68:1.2)]0.6,1.7) arc(68:113:1.2); 
       \node at (1.7, 2.8) {\footnotesize$\bl{u_\eps - u^{i}}$}; 
       \node at (2,1.9) {\footnotesize\textcolor{darkgreen}{\textbf{$D_1$}}}; 
       \node at (2,0) {\footnotesize\textcolor{red}{\textbf{$D_2$}}}; 
      \end{tikzpicture} 
      \caption{Illustration of the bi-layer model geometry for an ultrasound imaging experiment.}
      \label{fig:bilayer}
    \end{figure}

\paragraph{Geometry.}
We consider the two-dimensional setting $\mathbb{R}^2$ with Cartesian coordinates $(x,z)$. Let $D$ be an open bounded domain with at least Lipschitz boundary regularity. The medium $D$ is stratified into two subdomains $D_1$ and $D_2$, separated by the flat interface
\[
\Sigma^\star := \{(x,z)\in D : z=d^\star\}, \qquad d^\star\in\mathbb{R}^{+},
\]
where, as illustrated in Figure \ref{fig:bilayer}, we define
\[
D_1:=\{(x,z)\in D : z<d^\star\},\qquad D_2:=\{(x,z)\in D : z>d^\star\}.
\]
 
\noindent Let $c_m>0$ denote the speed of sound in the outer medium $\mathbb R^2\setminus\overline D$ and $n_m:=1/c_m^2$ the corresponding index, so that $k_0=\omega/c_m=\omega\sqrt{n_m}$, and  $c_1>0$ and $c_2>0$ be the background speeds of sound in $D_1$ and $D_2$, respectively. In each layer $D_i$, $i\in\{1,2\}$, we consider a collection of small heterogeneities of size $\varepsilon r_0>0$, denoted by
$(S_j^{(i),\varepsilon})_{j\in\{1,\ldots,N^{(i)}\}}$, randomly distributed in $D_i$. The statistical distribution of the scatterers will be specified in the next subsection.
 
\paragraph{Microstructure model} The index in $D$ is random and has the form
\begin{equation}\label{eq:refractiveindex}
\forall \mathbf x\in D,\quad
n_\varepsilon(\mathbf x):=
n^{(1)}\!\left(\frac{\mathbf x}{\varepsilon}\right)\mathbbm 1_{D_1}(\mathbf x)
+n^{(2)}\!\left(\frac{\mathbf x}{\varepsilon}\right)\mathbbm 1_{D_2}(\mathbf x),
\end{equation}
and
\[
n^{(i)}:=n_m^{(i)}\mathbbm 1_{\mathbb R^2\setminus\overline{\bigcup_{j}S_j^{(i)}}}
+\sum_{j=1}^{+\infty}n_j^{(i)}\mathbbm 1_{S_j^{(i)}},
\]
where $n_m^{(i)},(n_j^{(i)})_j\in(n_-,n_+)$ with $0<n_-\le n_+<\infty$ and
$S^{(i)}:=(S_j^{(i)})_{j\in\mathbb N}$ corresponds to a collection of
scatterers of diameter $r_0$ whose centers are sampled according to a
stationary point process. We suppose that the two point processes are
independent.
Note that consequently $S_j^{(i),\varepsilon}=\varepsilon S_j^{(i)}$, $\varepsilon >0$.
 
\paragraph{Frequency domain.} We work in the frequency domain at angular frequency $\omega$ within the transducer bandwidth
\[
\mathcal{BW}:=[\omega_c-B,\omega_c+B],
\]
where $\omega_c$ is the central angular frequency and $B<\omega_c$.

\paragraph{Linear Probe.} We consider a linear probe that lies outside $D$ and is placed along the acquisition line $z=0$,
\[
\mathcal P=[-L,L]\times\{0\},
\]
where $L>0$. We denote the positions of the transducers by $\mathbf{x}_r$ or $\mathbf{x}_e$,
depending on whether we are speaking of a receiving or an emitting element. 
\paragraph{The incident wave.}
In the present work, for an emitting element located at $\mathbf x_e\in\mathcal P$, the incident field is defined by
\[
u^{\mathrm i}(\mathbf x,\mathbf x_e;\omega):=\Gamma^{k_0}(\mathbf x,\mathbf x_e),\qquad k_0:=\frac{\omega}{c_m},
\]
where $k_0$ is the wavenumber of the outer medium, and  $\Gamma^{k_0}(\cdot,\mathbf x_e)$ denotes the free-space Green function in $\mathbb R^2$, namely the unique outgoing solution of
\begin{equation}
\Delta_{\mathbf x}\Gamma^{k_0}(\mathbf x,\mathbf x_e)+k_0^2\Gamma^{k_0}(\mathbf x,\mathbf x_e)=-\delta(\mathbf x-\mathbf x_e)\qquad \text{in }\mathbb R^2.
\label{eq:helmholtz_free_space}
\end{equation}
\paragraph{Measurement model.}
The probe is an array of transducers. Since each element of the probe is controlled independently, we can easily access a measurement matrix at each frequency for the model. We denote by $u_\varepsilon(\mathbf x,\mathbf x_e;\omega)$ the total field at the point $\mathbf x$ generated by the emitter $\mathbf x_e\in\mathcal P$ at the angular frequency $\omega$, solution of~\eqref{eq:helmholtz_bilayer_relative} below, and by $u_\varepsilon^s:=u_\varepsilon-u^{\mathrm i}$ the scattered field. 
In ultrasound imaging, the array emits waves that propagate throughout the tissue and are scattered by small heterogeneities. The backscattered waves are then recorded by the receiving elements of the probe. This acquisition process can be summarized as follows:
\begin{itemize}
  \item First, one element of the probe, $\mathbf x_e \in \mathcal{P}$, emits an incident wave into the medium, $u^{\mathrm i}(\mathbf x,\mathbf x_e;\omega)$.
  \item The incident wave propagates throughout the medium and is scattered by the heterogeneities.
  \item The backscattered field $u_\varepsilon^s(\mathbf x_r,\mathbf x_e;\omega)$ is recorded by all receiver elements of the probe $\{\mathbf{x}_r\}_{r=1}^{N_p}\subset\mathcal{P}$.
  \item Repeating this experiment for each emitting element yields the reflection matrix, which depends on the emitter and receiver position, and frequency. 
\end{itemize}
The data is represented by a frequency-dependent reflection matrix, $M(\cdot,\cdot;\omega)\in \mathbb{C}^{N_p\times N_p}$, defined as 
\begin{equation}
M(\mathbf x_r,\mathbf x_e;\omega):=u_\varepsilon^s(\mathbf x_r,\mathbf x_e;\omega).
\label{eq:def_matrice_reflexion}
\end{equation}
 In the continuous setting, we write $M \in L^2(\mathcal{P}\times \mathcal{P}\times \mathcal{BW})$.
\paragraph{The governing equation}
The total field $u_\varepsilon$ is the solution of the following
Helmholtz equation in $\mathbb R^2$:
\begin{equation}
\begin{cases}
\displaystyle
\Delta u_\varepsilon+\omega^2\left(
 n_m\mathbbm1_{\mathbb R^2\setminus\overline D}
 +n_\varepsilon(\mathbf x)\mathbbm 1_D\right)u_\varepsilon
=-\delta(\mathbf x-\mathbf x_e),
&\mathbf x\in\mathbb R^2,\\[6pt]
\displaystyle
\lim_{|\mathbf x|\to+\infty}|\mathbf x|^{1/2}
\bigl(\partial_{|\mathbf x|}u_\varepsilon^s(\mathbf x,\mathbf x_e;\omega)
-ik_0u_\varepsilon^s(\mathbf x,\mathbf x_e;\omega)\bigr)=0,
\end{cases}
\label{eq:helmholtz_bilayer_relative}
\end{equation}
 
\begin{theorem}[Well-posedness]
Let $n_\varepsilon$ be the refractive index defined
in~\eqref{eq:refractiveindex}. For every emitter
$\mathbf x_e\in\mathcal P$ and every frequency
$\omega\in\mathcal{BW}$, the scattering
problem~\eqref{eq:helmholtz_bilayer_relative} admits a unique solution
\[
u_\varepsilon(\cdot,\mathbf x_e;\omega)
\in H^1_{\mathrm{loc}}\bigl(\mathbb R^2\setminus\{\mathbf x_e\}\bigr).
\]
\end{theorem}
\noindent For background on the outgoing Helmholtz problem in heterogeneous
media, see~\cite[Section~3]{patrickjoly}.
 
\section{Homogenized problem and effective parameters}
\label{sec:homogenized-problem}
In practical situations, the scatterers are usually of typical size $\varepsilon r_0$ with
$\varepsilon>0$ and $r_0>0$ of a few microns, around two orders of magnitude below the central wavelength. Therefore, it is natural to use stochastic homogenization methods to characterize the scattered field
$u_\varepsilon^s:=u_\varepsilon-u^{\mathrm i}$ in our setting. 
The purpose of this section is to relate the microscopic properties of
the randomly distributed scatterers to the effective acoustic parameters
of the medium.

For $i,k\in\{1,2\}$, we define the covariance functions
\begin{equation}
C_{ik}(\mathbf y)
:=\mathbb E\left[
\left(n^{(i)}(\mathbf 0)-\mathbb E[n^{(i)}]\right)
\left(n^{(k)}(\mathbf y)-\mathbb E[n^{(k)}]\right)
\right].
\label{eq:def_covariance}
\end{equation}
We write $n_i^\star=\mathbb{E}[n^{(i)}(0)]$, for $i\in\{1,2\}$.
We assume that the random fields $n^{(1)}$ and $n^{(2)}$
are stationary, ergodic, and independent.
 
Following \cite[Equation~(6)]{articlequentin}, we assume that
there exists a bounded, nonnegative, nonincreasing function
$\Phi:\mathbb{R}_+\to\mathbb{R}_+$ such that
\begin{equation}
\label{eq:covariance-decay}
|C_{ik}(\mathbf y)|\leq \Phi(|\mathbf y|),
\qquad i,k\in\{1,2\},
\qquad
\int_{\mathbb{R}^2}\Phi(|\mathbf y|)|\mathbf y|^p\,d\mathbf y<\infty
\quad\text{for some }p>2.
\end{equation}
In particular, $C_{ik}\in L^1(\mathbb{R}^2)$.
Moreover, independence implies $C_{12}=C_{21}=0$.
 
\begin{theorem}[Homogenized deterministic problem]
For $\mathbf x_e\in\mathcal P$, $\omega\in\mathcal{BW}$ and every compact
set $K\Subset\mathbb R^2\setminus\{\mathbf x_e\}$,
$u_\varepsilon(\cdot,\mathbf x_e;\omega)$ converges almost surely,
weakly in $H^1(K)$, as $\varepsilon\to0$, to the unique outgoing
solution $u^\star(\cdot,\mathbf x_e;\omega)\in H^1(K)$ of
\begin{equation}
\begin{cases}
\displaystyle
\Delta u^\star+\omega^2\left(
 n_m\mathbbm1_{\mathbb R^2\setminus\overline D}
 +n_1^\star\mathbbm 1_{D_1}+n_2^\star\mathbbm 1_{D_2}
\right)u^\star=-\delta(\mathbf x-\mathbf x_e),
&\mathbf x\in\mathbb R^2,\\[6pt]
\displaystyle
\lim_{|\mathbf x|\to+\infty}|\mathbf x|^{1/2}
\left(\partial_{|\mathbf x|}u^{s,\star}(\mathbf x,\mathbf x_e;\omega)
-ik_0u^{s,\star}(\mathbf x,\mathbf x_e;\omega)\right)=0,
\end{cases}
\label{eq:deterministe}
\end{equation}
\end{theorem}
The homogenized medium is piecewise constant, with effective indices
$n_1^\star$ and $n_2^\star$. Therefore the corresponding effective speed
of sound is defined by
\[
c_i^\star:=\frac{1}{\sqrt{n_i^\star}},\qquad i\in\{1,2\}.
\]
 
\subsection{First-order random correction}
In this subsection, we introduce the Green function $G^\star$ of the homogenized two-layer medium and give the first-order expansion of $u_\varepsilon$ around $u^\star$ (Theorem~\ref{thm:u_eps_assymp}). The fluctuations of the microstructure appear as a correction weighted by the product of two homogenized Green functions.
Let $G^\star(\cdot,\mathbf r';\omega)$ denote the Green function
associated with the homogenized problem. For a fixed source point
$\mathbf r'\in\mathbb R^2$, the function
$G^\star(\cdot,\mathbf r';\omega)$ is the unique outgoing solution of
\begin{equation}
\begin{aligned}
\Delta_{\mathbf r}G^\star(\mathbf r,\mathbf r';\omega)
+\omega^2\Bigl(&n_m\mathbbm1_{\mathbb R^2\setminus\overline D}(\mathbf r)
+n_1^\star\mathbbm 1_{D_1}(\mathbf r)
+n_2^\star\mathbbm 1_{D_2}(\mathbf r)\Bigr)
G^\star(\mathbf r,\mathbf r';\omega)
=-\delta(\mathbf r-\mathbf r')
\qquad\text{in }\mathbb R^2.
\end{aligned}
\label{eq:eq_green_homogeneized}
\end{equation}
In~\cite{articlequentin}, first-order asymptotics of the field $u_\varepsilon$
were established in terms of $G^\star$ for an underlying homogeneous medium.
The corresponding expansion for a two-layer medium is stated below.
 
\begin{theorem}[First-order asymptotics of $u_\varepsilon$]
For every $\mathbf x_e,\mathbf x_r\in\mathcal P$ and
$\omega\in\mathcal{BW}$, the total field $u_\varepsilon(\mathbf x_r,\mathbf x_e;\omega)$
satisfies, for any $\alpha<2$:
\begin{align}
u_\varepsilon(\mathbf x_r,\mathbf x_e;\omega)
={}&u^\star(\mathbf x_r,\mathbf x_e;\omega)
+\omega^2\sum_{i=1}^{2}\int_{D_i}
\left[n^{(i)}\left(\frac{\mathbf x}{\varepsilon}\right)-n_i^\star\right]
G^\star(\mathbf x_r,\mathbf x;\omega)
G^\star(\mathbf x,\mathbf x_e;\omega)\,d\mathbf x
+\mathcal O(\varepsilon^\alpha)
\label{eq:teoremau_rewritten}
\end{align}
\label{thm:u_eps_assymp}
\end{theorem}
Here the remainder $\mathcal O(\varepsilon^\alpha)$ is understood in the mean-square sense, i.e.\ its second moment $\mathbb E[|\cdot|^2]^{1/2}$ is $\mathcal O(\varepsilon^\alpha)$. The proof is a direct extension of Proposition B.1 of~\cite{articlequentin}.
 
Let us comment on the order of magnitude of the first-order term in~\eqref{eq:teoremau_rewritten}. It is a centered random variable of the form $\sum_{i}\int_{D_i}\bigl[n^{(i)}(\mathbf x/\varepsilon)-n_i^\star\bigr]f(\mathbf x)\,d\mathbf x$, with the deterministic function $f(\mathbf x):=\omega^2G^\star(\mathbf x_r,\mathbf x;\omega)G^\star(\mathbf x,\mathbf x_e;\omega)$. Since $n^{(1)}$ and $n^{(2)}$ are independent and $C_{ii}\in L^1(\mathbb R^2)$ by~\eqref{eq:covariance-decay}, its variance is
\[
\sum_{i=1}^2\iint_{D_i\times D_i}C_{ii}\Bigl(\frac{\mathbf x'-\mathbf x}{\varepsilon}\Bigr)f(\mathbf x)\overline{f(\mathbf x')}\,d\mathbf x\,d\mathbf x'
=\varepsilon^2\sum_{i=1}^2\Bigl(\int_{\mathbb R^2}C_{ii}(\mathbf s)\,d\mathbf s\Bigr)\int_{D_i}|f(\mathbf x)|^2\,d\mathbf x+o(\varepsilon^2).
\]
The first-order term is therefore of order $\varepsilon$ (in dimension two), whereas the remainder is $\mathcal O(\varepsilon^\alpha)$ with $\alpha$ that can be chosen in $(1,2)$: the expansion~\eqref{eq:teoremau_rewritten} is informative, the first-order term, which generates the speckle, being dominant with respect to the remainder.
\subsection{Formulation of the inverse problem}
 
The previous analysis provides an approximation of the measurements
in terms of the effective properties of the homogenized medium and
of the random fluctuations of the microstructure. We now state the inverse problem: recover $\mathbf p^\star=(c_1^\star,c_2^\star,d^\star)$ from the multistatic measurements $M$, which are approximated through Theorem~\ref{thm:u_eps_assymp},
\[
M(\mathbf x_r,\mathbf x_e;\omega),
\qquad\mathbf x_e,\mathbf x_r\in\mathcal P,
\qquad\omega\in\mathcal{BW},
\]
where the true effective parameters
\[
\mathbf p^\star=(c_1^\star,c_2^\star,d^\star)
\]
are unknown. Our objective is to recover the effective sound speeds
$c_1^\star$ and $c_2^\star$ of the two layers, together with the true
position $d^\star$ of the interface.
 
\section{Imaging functionals}
\label{sec:imaging-functionals}
Following~\cite{articlequentin}, we interpret the imaging functional as
an integral operator whose kernel is the point-spread function,  see definition \ref{def:PSF}.  We first
introduce a general imaging functional associated with a given
Green function. We then consider two particular cases: free-space
backpropagation and two-layer backpropagation.
 
\subsection{General imaging functional and point-spread function}
The points in the physical domain $D$ are denoted by $\mathbf y$.
Let $\mathcal K(\mathbf y',\mathbf x;\omega)$ denote the Green's function
used to backpropagate the measurements from a point
$\mathbf x\in\mathcal P$ of the probe to a trial point
$\mathbf y'\in D'$.
 
\begin{definition}[Imaging functional]
The imaging functional associated with the backpropagation kernel
$\mathcal K$ is defined by
\begin{equation}
\mathcal I_{\mathcal K}(\mathbf y')
:=\int_{\mathcal{BW}}\int_{\mathcal P}\int_{\mathcal P}
\overline{M(\mathbf x_r,\mathbf x_e;\omega)}
\,\mathcal K(\mathbf y',\mathbf x_e;\omega)
\,\mathcal K(\mathbf y',\mathbf x_r;\omega)
\,d\mathbf x_e\,d\mathbf x_r\,d\omega,
\qquad\mathbf y'\in D',
\label{eq:general-imaging-functional}
\end{equation}
where $D'$ is the imaging domain.
\label{def:imaging-functional}
\end{definition}
 
\noindent For each supposed point $\mathbf y'$, this functional backpropagates the
measured response from every emitter-receiver pair and sums the
resulting contributions over the probe aperture and the frequency band.
Constructive interference is expected at points whose travel times are
consistent with the chosen backpropagation model.
 
Using the first-order expansion \eqref{eq:teoremau_rewritten}, the
measurement matrix can be approximated by
\begin{equation}
\begin{aligned}
M(\mathbf x_r,\mathbf x_e;\omega)
={}&M_{\Sigma}^{\star}(\mathbf x_r,\mathbf x_e;\omega)
+\omega^2\sum_{i=1}^{2}\int_{D_i}
\left[n^{(i)}\left(\frac{\mathbf y}{\varepsilon}\right)-n_i^\star\right]
G^\star(\mathbf x_r,\mathbf y;\omega)
G^\star(\mathbf y,\mathbf x_e;\omega)\,d\mathbf y
+\mathcal O(\varepsilon^{3/2}).
\end{aligned}
\label{eq:measurement-matrix-decomposition}
\end{equation}
Here,
\begin{equation}
M_{\Sigma}^{\star}(\mathbf x_r,\mathbf x_e;\omega)
:=G^\star(\mathbf x_r,\mathbf x_e;\omega)
-\Gamma^{k_0}(\mathbf x_r,\mathbf x_e;\omega)
\label{eq:interface-measurement-contribution}
\end{equation}
is the scattered field generated by the homogenized two-layer
background, namely the contribution associated with the interface
$\Sigma^\star$ and the boundary of $D$.\\
Substituting \eqref{eq:measurement-matrix-decomposition} into
\eqref{eq:general-imaging-functional} separates the contributions
of the interface and the boundary of $D$ from those of the scatterers:
\begin{equation}
\mathcal I_{\mathcal K}(\mathbf y')
=\mathcal I_{\Sigma,\mathcal K}(\mathbf y')
+\sum_{i=1}^{2}\int_{D_i}
\left[n^{(i)}\left(\frac{\mathbf y}{\varepsilon}\right)-n_i^\star\right]
F_{\mathcal K}(\mathbf y',\mathbf y)\,d\mathbf y
+\mathcal O(\varepsilon^{3/2}),
\qquad\mathbf y'\in D',
\label{eq:general-imaging-decomposition}
\end{equation}
where
\begin{equation}
\mathcal I^{}_{\Sigma,\mathcal K}(\mathbf y')
:=\int_{\mathcal{BW}}\int_{\mathcal P}\int_{\mathcal P}
\overline{M_{\Sigma}^{\star}(\mathbf x_r,\mathbf x_e;\omega)}
\,\mathcal K(\mathbf y',\mathbf x_e;\omega)
\,\mathcal K(\mathbf y',\mathbf x_r;\omega)
\,d\mathbf x_e\,d\mathbf x_r\,d\omega
\label{eq:general-interface-contribution}
\end{equation}
is the contribution generated by the interface and the boundary of $D$.
 
\begin{definition}[Point-spread function]\label{def:PSF}
The point-spread function associated with the backpropagation kernel
$\mathcal K$ is defined by
\begin{equation}
F_{\mathcal K}(\mathbf y',\mathbf y)
:=\int_{\mathcal{BW}}\omega^2
\left(\int_{\mathcal P}
\mathcal K(\mathbf y',\mathbf x_r;\omega)
\overline{G^\star(\mathbf x_r,\mathbf y;\omega)}
\,d\mathbf x_r\right)^2d\omega.
\label{eq:general-point-spread-function}
\end{equation}
\end{definition}
 
The point-spread function $\mathbf y'\mapsto F_{\mathcal{K}}(\mathbf{y'},\mathbf y)$  describes the image generated by a point-like reflector
located at $\mathbf y\in D$. When the backpropagation model coincides with the true effective background, the point-spread function exhibits a sharply focused peak at the position of the reflector, whose size is limited by diffraction and is governed by the aperture of the probe and by the bandwidth, see for instance~\cite{bleistein2001mathematics,ammari2013mathematical,szabo2014diagnostic}, and~\cite{articlequentin} for the configuration considered here. If the background parameters are
misspecified, the predicted travel times are biased, resulting in a
displacement and broadening of the reconstructed peak.
 
We consider two cases in which the measurements are
backpropagated, the first one is the classical one, using the free-space Green's function, we take
\[
\mathcal K(\mathbf y',\mathbf x;\omega)
=\Gamma^{k_0}(\mathbf y',\mathbf x;\omega).
\]
We now consider the case in which the measurements are backpropagated
using a two-layer Green's function.
\subsection{Layered backpropagation}
\label{subsec:layered-backpropagation}
Let
\[
\mathbb H_1^d
:=
\left\{
(x,z)\in\mathbb R^2:z<d
\right\},
\qquad
\mathbb H_2^d
:=
\left\{
(x,z)\in\mathbb R^2:z>d
\right\}
\]
be two infinite layers separated by the flat interface
\[
\Sigma^d
:=
\left\{
(x,z)\in\mathbb R^2:z=d
\right\}.
\]
 
The Green's function for a layered medium admits a classical
Sommerfeld integral representation; see, for instance,
\cite{chew1995waves}. To derive this representation, we apply
the Fourier transform with respect to the horizontal variable $x$. For each transverse Fourier variable \(\xi\in\mathbb R\) and each layer
\(j\in\{1,2\}\), we define the vertical spectral wavenumber
\begin{equation}
\gamma_j(\xi,\omega)
:=
\sqrt{\xi^2-k_j^2}.
\label{eq:vertical-spectral-wavenumber}
\end{equation}
The branch of the square root is chosen such that $
\operatorname{Re}\gamma_j(\xi,\omega)\geq0$, $\operatorname{Im}\gamma_j(\xi,\omega)\leq0$.
This choice ensures exponential decay for evanescent modes and the
outgoing radiation condition for propagating modes.
The Green's function and
its normal derivative are continuous across the interface. 
Imposing these transmission conditions on the Fourier modes gives the
reflection and transmission coefficients. For a wave incident from
layer \(i\) onto layer \(j\), they are
\begin{equation}
R_{ij}(\xi,\omega)
:=
\frac{
\gamma_i(\xi,\omega)-\gamma_j(\xi,\omega)
}{
\gamma_i(\xi,\omega)+\gamma_j(\xi,\omega)
},
\qquad
T_{ij}(\xi,\omega)
:=
\frac{
2\gamma_i(\xi,\omega)
}{
\gamma_i(\xi,\omega)+\gamma_j(\xi,\omega)
}.
\label{eq:reflection-transmission-coefficients}
\end{equation}
In particular,
\[
R_{21}=-R_{12},
\qquad
T_{ij}=1+R_{ij}.
\]

\begin{definition}[Green's function for two infinite layers]\label{def:green-two-layers}
Let $\mathbf r=(x,z)$, $\mathbf r'=(x',z')$ denote the observation and source points, respectively. The Green's
function associated with the two-layer background
\(\mathbf p=(c_1,c_2,d)\) is given by
\begin{equation}
\label{eq:defgreentwolayers}
G^{\mathbf p}(\mathbf r,\mathbf r';\omega)
=
\begin{cases}
\displaystyle
\Gamma^{k_2}(\mathbf r,\mathbf r';\omega)
+
\frac{1}{4\pi}
\int_{-\infty}^{\infty}
R_{21}(\xi,\omega)
\frac{
e^{-\gamma_2(\xi,\omega)|z+z'-2d|}
}{
\gamma_2(\xi,\omega)
}
e^{\mathrm i\xi(x-x')}
\,d\xi,
&
z>d,\quad z'>d,
\\[12pt]
\displaystyle
\frac{1}{4\pi}
\int_{-\infty}^{\infty}
T_{21}(\xi,\omega)
\frac{
e^{\gamma_1(\xi,\omega)(z-d)
-\gamma_2(\xi,\omega)(z'-d)}
}{
\gamma_2(\xi,\omega)
}
e^{\mathrm i\xi(x-x')}
\,d\xi,
&
z<d,\quad z'>d,
\\[12pt]
\displaystyle
\frac{1}{4\pi}
\int_{-\infty}^{\infty}
T_{12}(\xi,\omega)
\frac{
e^{-\gamma_2(\xi,\omega)(z-d)
+\gamma_1(\xi,\omega)(z'-d)}
}{
\gamma_1(\xi,\omega)
}
e^{\mathrm i\xi(x-x')}
\,d\xi,
&
z>d,\quad z'<d,
\\[12pt]
\displaystyle
\Gamma^{k_1}(\mathbf r,\mathbf r';\omega)
+
\frac{1}{4\pi}
\int_{-\infty}^{\infty}
R_{12}(\xi,\omega)
\frac{
e^{-\gamma_1(\xi,\omega)|z+z'-2d|}
}{
\gamma_1(\xi,\omega)
}
e^{\mathrm i\xi(x-x')}
\,d\xi,
&
z<d,\quad z'<d.
\end{cases}
\end{equation}
\end{definition}

\noindent For layered backpropagation, we take
\[
\mathcal K(\mathbf y',\mathbf x;\omega)
=G^{\mathbf p}(\mathbf y',\mathbf x;\omega).
\]
\subsection{About the contribution of the boundaries in the image}
\label{subsec:infinite-layer-approximation}
 
To simplify the analysis, we choose in the rest of the paper to neglect the contributions of the boundaries of $D$ in the image. 
In practice, this means replacing $G^\star$ by $G^{p^\star}$ in the quantities $I_{\Sigma, \mathcal K}$ and $F_{\mathcal K}$:
\begin{align*}
I_{\Sigma, \mathcal K} \longleftarrow \int_{\mathcal{BW}}  \iint_{\mathcal{P}^2} \overline{G^{p^\star}(\mathbf x_r,\mathbf x_e;\omega)-\Gamma^{k_0}(\mathbf x_r,\mathbf x_e;\omega)}\,\mathcal K(\mathbf y',\mathbf x_e;\omega)
\,\mathcal K(\mathbf y',\mathbf x_r;\omega)
\,d\mathbf x_e\,d\mathbf x_r\,d\omega,
\end{align*} and
\begin{align*}
F_{\mathcal K}(\mathbf y',\mathbf y)
\longleftarrow  \int_{\mathcal{BW}}\omega^2
\left(\int_{\mathcal P}
\mathcal K(\mathbf y',\mathbf x_r;\omega)
\overline{G^{p^\star}(\mathbf x_r,\mathbf y;\omega)}
\,d\mathbf x_r\right)^2d\omega.
\end{align*}

This approximation is motivated by the acquisition geometry and by the
restriction of the measurements to the time window containing the
echoes of interest. Reflections from remote boundaries arrive either earlier or later than the signal coming from the micro-structure,  and can therefore be removed by time gating. 
This is equivalent to assuming that $c_m=c_1^\star$, both being \emph{unknown}. 
\section{Interface contribution and PSF in the paraxial regime}
In the following, we use the infinite-layer approximation and work in the paraxial regime
to characterize the different contributions to the imaging functional.
\subsection{Paraxial asymptotic regime}\label{sec:paraxial}
 
The asymptotic regime considered in our model is motivated by realistic ultrasound imaging configurations, see Table~\ref{tab:values_ultrasound}. In practice, wave propagation takes place at the macroscopic scale of the organ or tissue, whereas the individual scatterers responsible for speckle are much smaller than the wavelength. To clarify the orders of magnitude involved, we recall typical values encountered in medical ultrasound imaging.
 
\begin{table}[H]
\centering
\caption{Typical orders of magnitude in ultrasound imaging.}
\label{tab:values_ultrasound}
\begin{tabular}{|lc|}
\hline
\textbf{Quantity} & \textbf{Typical values} \\ \hline
Probe aperture, $\lvert \mathcal P \rvert$ & $2-4\,\mathrm{cm}$ \\ \hline
Central frequency, $f_c$ & $1-10\,\mathrm{MHz}$ \\ \hline
Speed of sound, $c$ & $1400-1600\,\mathrm{m}\,\mathrm{s}^{-1}$ \\ \hline
Central wavelength, $\lambda_c = c/f_c$ &  $\sim$ $0.1-1\,\mathrm{mm}$ \\ \hline
Scatterer size, $\varepsilon r_0$ & $\sim$  $6\,\mu\mathrm{m}$ \\ \hline
Dimensions of the domain $D$ & $\sim$ $10-15\,\mathrm{cm}$ $\times$ $5\,\mathrm{cm}$ \\ \hline
\end{tabular}
\end{table}
 
\noindent In our model, these values correspond to the following scale separation:
\[
\varepsilon r_0 \ll \frac{2\pi c}{\omega_c} \ll \lvert \mathcal P \rvert \ll \operatorname{diam}(D).
\]
The first inequality motivates the use of homogenization techniques to describe the cumulative effect of a large number of microscopic scatterers. 
In addition, the geometry of ultrasound imaging suggests another asymptotic simplification: the paraxial regime. Indeed, in a typical acquisition, the probe is placed on the boundary of the medium and the waves mainly propagate in the axial direction. The lateral aperture of the probe and the lateral variations of the imaging points remain small compared with the propagation distance.
The paraxial regime corresponds to a high-frequency, small-angle propagation approximation. It allows us to derive explicit asymptotic expressions for the imaging functional and to quantify how the focusing depends on the aperture, the bandwidth, and the sound speed used in the backpropagation.
\begin{definition}[Paraxial regime]\label{def:paraxial}
Let $0<\eta\ll 1$. The paraxial regime corresponds to the following scalings.
 
\smallskip
\noindent\textbf{Spatial scaling.}
\[
\mathbf y'= \bigl(\eta^{1/2}(y')^\perp,(y')^\shortparallel\bigr),\qquad
\mathbf y= \bigl(\eta^{1/2}y^\perp,y^\shortparallel\bigr),\qquad
\mathbf x=(\eta^{1/2}x^\perp,0).
\]
\smallskip
\noindent\textbf{High-frequency broadband scaling.}
We denote the rescaled angular frequency $\tilde{\omega}$ defined by
$\omega= \frac{\tilde{\omega}}{\eta}$ and the bandwidth $\mathcal{BW}=\frac{\tilde{\mathcal{BW}}}{\eta}$.
 
\smallskip
\noindent\textbf{Probe scaling.} For the probe, we consider
\[
\mathcal P=\eta^{1/2}\tilde{\mathcal P},\qquad\tilde{\mathcal P}=[-\tilde{L},\tilde{L}],
\]
where $\tilde{L}>0$ is fixed.
The transverse Fourier variables (for the layered Green function) are scaled as
\[
\xi=\widetilde\xi\,\frac{\omega}{\sqrt\eta\,c_j}.
\]
Thus $\dfrac{\xi}{k_j(\omega)}=\mathcal O(\sqrt\eta)$,
which means that only small propagation angles with respect to the
longitudinal direction contribute at leading order. In particular, to consider the propagating waves we introduce
\[
\zeta_j(\xi,\omega):=\sqrt{k_j(\omega)^2-\xi^2},
\]
for which we have the paraxial expansion
\[
\zeta_j(\xi,\omega)=\frac{\omega}{\eta c_j}-\frac{\omega}{2c_j}\widetilde\xi^{\,2}+\mathcal O(\eta).
\]
\end{definition}
\subsection{Asymptotic expression of the interface contribution of the imaging functional}\label{sec:interfacecontrib}
In this section, we derive an expression for the contribution of the interface in the image,  described by a function $\mathcal{G}_\Sigma$.   We then show that the effective speed of sound and depth of the interface can be recovered by maximising the interface contribution (Proposition \ref{prop:focusing_c1}). We then discuss the sharpness of the estimator and the resolution of the reconstruction.
 
\begin{theorem}[Paraxial expression of the interface contribution]\label{thm:interface}
Let $c>0$ be the supposed sound speed used in the free-space
backpropagation, $k:=\omega/c$, and let $\mathbf y'=(x',z')\in D'$.
Consider the interface contribution~\eqref{eq:general-interface-contribution} to the imaging functional~\eqref{eq:general-imaging-functional} with the free-space backpropagation kernel $\mathcal K=\Gamma^{k}$, in the infinite-layer approximation of Section~\ref{subsec:infinite-layer-approximation}:
\[
\mathcal I_{\Sigma,\Gamma^k}(\mathbf y')
=\int_{\mathcal{BW}}\iint_{\mathcal P^2}
\overline{G^{\mathbf p^\star}(\mathbf x_r,\mathbf x_e;\omega)-\Gamma^{k_0}(\mathbf x_r,\mathbf x_e;\omega)}
\,\Gamma^{k}(\mathbf y',\mathbf x_e;\omega)\,\Gamma^{k}(\mathbf y',\mathbf x_r;\omega)
\,d\mathbf x_e\,d\mathbf x_r\,d\omega .
\]
Then, in the paraxial regime, $\mathcal I _{\Sigma,\Gamma^k}$
admits the expansion
\[
\begin{aligned}
\mathcal I _{\Sigma,\Gamma^k}(\mathbf y')
=\eta^{3/2}\Bigg[{}
&\frac{\tilde{L}^2}{32\pi^2}\,
\frac{c_2^\star-c_1^\star}{c_1^\star+c_2^\star}
\int_{\tilde{\mathcal{BW}}}
 e^{i\frac{2\omega}{\eta}\left(\frac{z'}{c}-\frac{d^\star}{c_1^\star}\right)}
 e^{i\omega\frac{(x')^2}{cz'}}
 \frac{c}{\omega z'}
 \sqrt{\frac{\pi c_1^\star}{\omega d^\star}}\,e^{i\pi/4}
\\[-1mm]
&\quad\times\mathcal G_{\Sigma}\!\left(
 \tilde{L}\omega\frac{x'}{cz'},\,
 \tilde{L}^2\omega\left(\frac{1}{2cz'}-\frac{1}{4d^\star c_1^\star}\right),\,
 \tilde{L}^2\frac{\omega}{2d^\star c_1^\star}
 \right)\,d\omega
 +\mathcal O(\eta)\Bigg].
\end{aligned}
\]
where the finite-aperture function is
\[
\mathcal G_{\Sigma}(u,v,w):=\int_{-1}^{1}\int_{-1}^{1}e^{-iu(s+t)}e^{iv(s^2+t^2)}e^{iwst}\,ds\,dt .
\]
See Figure~\ref{fig:GSigma}.\\
\end{theorem}
\noindent The proof of Theorem~\ref{thm:interface} can be found in Appendix~\ref{app:proofinterface}.\\
We can identify two important terms. The first exponential has the leading-order phase, since it oscillates at order $\eta^{-1}$; it therefore governs the sharp localization in the longitudinal direction. By the stationary phase principle in the frequency variable, the bright response associated with the interface is centered at depth
\[
(y')^\shortparallel=\frac{c}{c_1^\star}d^\star .
\]
 
The second important term is the finite-aperture function
\[
\mathcal G_{\Sigma}\!\left(\tilde{L}\tilde{\omega}\frac{(y')^\perp}{c (y')^\shortparallel},\,\tilde{L}^2\tilde{\omega}\left(\frac{1}{2c (y')^\shortparallel}-\frac{1}{4d^\star c_1^\star}\right),\,\tilde{L}^2\frac{\tilde{\omega}}{2d^\star c_1^\star}\right).
\]
This term describes the transverse oscillations created by the finite aperture.

\begin{figure}[H]
    \centering
    \includegraphics[width=0.75\textwidth]{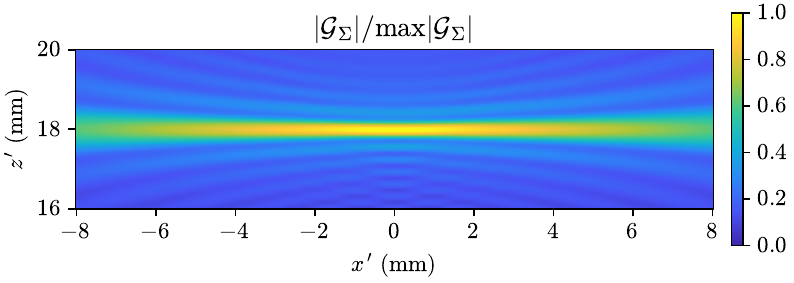}
    \caption{Modulus of the finite-aperture function $\mathcal G_\Sigma$ of Theorem~\ref{thm:interface}, normalized by its maximum, evaluated at the arguments $\bigl(u(\mathbf y'),v(\mathbf y'),w\bigr)$ given in Theorem~\ref{thm:interface} in physical variables, and displayed as a function of the supposed point $\mathbf y'=(x',z')$ (in mm). Free-space backpropagation in the matched case $c=c_1^\star=1540$~m/s, interface at depth $d^\star=18$~mm, half-aperture $L=20$~mm, single frequency $f=4$~MHz.}
    \label{fig:GSigma}
\end{figure}
 
\begin{remark}[Transverse localization window]\label{remark:G}
Contrary to the case of a quasi-point reflector, the finite-aperture function
$\mathcal G_{\Sigma}$ does not select a single transverse focusing point:
the interface is seen as an extended reflector.  The full width at half maximum of $\mathcal G_{\Sigma}$ delimits
the lateral region over which its contribution is reconstructed coherently.
In the matched case $c=c_1^\star$,  a stationary phase argument shows that its full width at half maximum is $L$ - which is half the length of the probe. 
See Figure~\ref{fig:GSigma}, where the aperture width is $2L=4$~cm.
\end{remark}
 
\begin{remark}[Time of flight of the interface]\label{rem:time-of-flight}
The times of flight of the echoes are accessible from the data, and we use them in
the numerical experiments. For the interface, the echo at normal incidence arrives at
the round-trip time $t_\Sigma$, and we set
\[
T_\Sigma:=\frac{t_\Sigma}{2}=\frac{d^\star}{c_1^\star}.
\]
$T_\Sigma$ is read on the data, without knowledge of the true parameters. When the
data are backpropagated with a supposed speed $c$, the interface appears in the image
at depth $cT_\Sigma$ (Theorem~\ref{thm:interface}).
\end{remark}
\begin{proposition}[Focusing criterion for the estimation of $c_1$]
\label{prop:focusing_c1}
Let $T_\Sigma$ be the time of flight of Remark~\ref{rem:time-of-flight}, and let
$w(\omega)$
be the third argument of $\mathcal G_\Sigma$ in Theorem~\ref{thm:interface}.
Assume that the probe is in the Fresnel regime with respect to the interface,
that is, $w(\omega)\gg1$ for every $\omega\in\tilde{\mathcal{BW}}$
(Remark~\ref{rem:fresnel}).
At $\mathbf y'=(0,cT_\Sigma)$, the modulus of the leading interface contribution is
proportional, with a multiplicative factor independent of $c$, to
\[
\left|
\int_{\tilde{\mathcal{BW}}}\frac{1}{\omega^{3/2}}
\mathcal G_\Sigma\!\left(
0,\,
\tilde{L}^2\omega\left[
\frac{1}{2c^2T_\Sigma}
-\frac{1}{4d^\star c_1^\star}
\right],\,
w(\omega)
\right)\,d\omega
\right|.
\]
Then
\[
c_1^\star=\operatorname*{arg\,max}_{c>0}
\left|\mathcal I_{\Sigma,\Gamma^k}\bigl(0,\,cT_\Sigma\bigr)\right|,
\qquad
d^\star=c_1^\star\,T_\Sigma .
\]
\end{proposition}
The proof is given in Appendix~\ref{app:proof-focusing_c1}.
\begin{remark}[Fresnel regime]\label{rem:fresnel}
The parameter $w$ is invariant under the scaling of Definition~\ref{def:paraxial}.
In physical variables, with $\lambda_1:=2\pi c_1^\star/\omega$,
\[
w=\frac{L^2\omega}{2d^\star c_1^\star}
=\pi N_F,
\]
where $N_F:=L^2/(\lambda_1 d^\star)$ is the Fresnel number of the half-aperture $L$
seen at the depth $d^\star$ of the interface. The condition $w\gg1$ is the Fresnel
(near-field) regime of the probe with respect to the interface, as opposed to the
Fraunhofer (far-field) regime $N_F\ll1$: the aperture covers many Fresnel zones of
the interface echo, which is the condition under which the stationary phase argument
in the proof of Proposition~\ref{prop:focusing_c1} applies.
Like the criterion itself, this condition can be checked from the data: since
$T_\Sigma$ is measured (Remark~\ref{rem:time-of-flight}), for $c_1^\star$ in an
admissible interval $[c_{\min},c_{\max}]$,
\[
w(\omega)\ \ge\ \frac{L^2\omega}{2c_{\max}^2T_\Sigma}.
\]
In the simulation of Section~\ref{sec:numerical} ($L=15$~mm,
$T_\Sigma=11.69~\mu$s, $c_1^\star=1540$~m/s), $w$ increases from $51$ at $2$~MHz to
$102$ at $4$~MHz, with $w\simeq76$ at $f_c=3$~MHz.
\end{remark}
\begin{remark}[Resolution in the narrow-band regime]
\label{rem:interface-focusing-resolution}
For $\tilde{\mathcal{BW}}=[\omega_c-B_p,\omega_c+B_p]$ with
$B_p/\omega_c\ll1$, the characteristic relative
width of this maximum is then
\[
\frac{\Delta c_1}{c_1^\star}
\sim\frac{d^\star c_1^\star}{\tilde{L}^2\omega_c}.
\]
\end{remark}
 
\begin{remark}[Accuracy of the interface depth estimation]
 
When the supposed speed is itself estimated, the resolution of the
interface depth also depends on the resolution $\Delta c_1$ of its
estimator. Let $\Delta d$ denote the characteristic resolution of the
physical interface depth $d^\star$. Since the reconstructed depth is
$cd^\star/c_1^\star$, a speed uncertainty $\Delta c_1$ induces a depth
uncertainty $(d^\star/c_1^\star)\Delta c_1$. Combining the two
characteristic contributions at $c=c_1^\star$ gives
\[
\Delta d\sim
\eta\sqrt{3}\,\frac{c_1^\star}{B_p}
+\frac{d^\star}{c_1^\star}\Delta c_1
\sim
\eta\sqrt{3}\,\frac{c_1^\star}{B_p}
+\frac{(d^\star)^2c_1^\star}{\tilde{L}^2\omega_c},
\]
where the last expression uses the
narrow-band remark~\ref{rem:interface-focusing-resolution}.
\end{remark}
\subsection[Asymptotic expression of the layered PSF for a reflector in D2]{Asymptotic expression of the layered PSF in the second layer}\label{sec:PSFsecondlayer}
In the previous section, we derived the leading-order behavior of the
interface contribution and characterized its focusing properties in the
paraxial regime. We now apply the same asymptotic techniques, in
particular the stationary phase principle, to analyze the point-spread
function in the second layer. This analysis yields an explicit mapping $\varphi_{\mathbf p}$ 
between the physical domain $D$ and the imaging domain $D'$, describing
how an error in the supposed parameters affects the reconstructed
position of a point-like reflector. We then describe the size of the focal spot (Corollary~\ref{cor:psf-near-focus}).
 
\begin{theorem}[Paraxial expression of the layered PSF in $D_2$]
\label{thm:psf-D2}
Let $\mathbf p=(c_1,c_2,d)$ and
$\mathbf p^\star=(c_1^\star,c_2^\star,d^\star)$ be respectively the
supposed effective parameters used in the backpropagation of the
imaging functional and the unknown real effective parameters of the
medium. Let $\mathbf y=(\eta^{1/2}y^\perp,y^\shortparallel)\in D_2$,
with $y^\shortparallel>d^\star$, denote the position of a reflector in
the second layer, and let
$\mathbf y'=(\eta^{1/2}(y')^\perp,(y')^\shortparallel)\in D_2'$, with
$(y')^\shortparallel>d$. Introduce the reconstructed and the true vertical times of flight,
\begin{equation}
T_{\mathbf p}\bigl((y')^\shortparallel\bigr):=\frac{(y')^\shortparallel-d}{c_2}+\frac{d}{c_1},\qquad T_{\mathbf p^\star}\bigl(y^\shortparallel\bigr):=\frac{y^\shortparallel-d^\star}{c_2^\star}
+\frac{d^\star}{c_1^\star}.
\label{eq:timeoffligth}
\end{equation}
Then, in the paraxial regime, the point-spread function in the second
layer associated with $\mathcal K=G^{\mathbf p}$ (Definition~\ref{def:PSF}, in the infinite-layer approximation of Section~\ref{subsec:infinite-layer-approximation}),
\[
F_{G^{\mathbf p}}(\mathbf y',\mathbf y)
=\int_{\mathcal{BW}}\omega^2
\left(\int_{\mathcal P}
G^{\mathbf p}(\mathbf y',\mathbf x_r;\omega)
\overline{G^{\mathbf p^\star}(\mathbf x_r,\mathbf y;\omega)}
\,d\mathbf x_r\right)^2d\omega,
\]
admits the following expression
\begin{equation}
\begin{aligned}
F_{G^{\mathbf p}}(\mathbf y',\mathbf y)
={}&\frac{\tilde{L}^2}{4\pi^2}
\left(\frac{c_1c_2}{c_1+c_2}\right)^{\!2}
\left(\frac{c_1^\star c_2^\star}{c_1^\star+c_2^\star}\right)^{\!2}
\frac{1}{(c_2c_2^\star)^2}
\frac{1}{\tau_{\mathbf p}((y')^\shortparallel)
\tau_{\mathbf p^\star}(y^\shortparallel)}
\\
&\times\int_{\tilde{\mathcal{BW}}}
 e^{i\frac{2\tilde{\omega}}{\eta}
 \left(T_{\mathbf p}((y')^\shortparallel)
 -T_{\mathbf p^\star}(y^\shortparallel)\right)}
 e^{i\tilde{\omega}\left(
 \frac{((y')^\perp)^2}{\tau_{\mathbf p}((y')^\shortparallel)c_2^2}
 -\frac{(y^\perp)^2}{\tau_{\mathbf p^\star}(y^\shortparallel)(c_2^\star)^2}
 \right)}
\\
&\quad\times\mathcal G\!\left(
 \tilde{\omega} \tilde{L}\left[
 \frac{y^\perp}{\tau_{\mathbf p^\star}(y^\shortparallel)(c_2^\star)^2}
 -\frac{(y')^\perp}{\tau_{\mathbf p}((y')^\shortparallel)c_2^2}
 \right],\,
 \frac{\tilde{\omega} \tilde{L}^2}{2}\left[
 \frac{1}{\tau_{\mathbf p}((y')^\shortparallel)c_2^2}
 -\frac{1}{\tau_{\mathbf p^\star}(y^\shortparallel)(c_2^\star)^2}
 \right]\right)^{\!2}\,d\tilde{\omega}+\mathcal O(\eta),
\end{aligned}
\label{eq:assymppsf}
\end{equation}
where
\[
\tau_{\mathbf p}((y')^\shortparallel)
:=\frac{(y')^\shortparallel-d}{c_2}+\frac{dc_1}{c_2^2},
\qquad
\tau_{\mathbf p^\star}(y^\shortparallel)
:=\frac{y^\shortparallel-d^\star}{c_2^\star}
+\frac{d^\star c_1^\star}{(c_2^\star)^2},
\]
and
\[
\mathcal G(u,v):=\int_{-1}^{1}e^{ius}e^{ivs^2}\,ds.
\]
See Figure~\ref{fig:G}.
\end{theorem}
The proof of Theorem~\ref{thm:psf-D2} can be found in
Appendix~\ref{app:proofpsf}.
 
\begin{corollary}\label{cor:mapping}
For a fixed $\mathbf p=(c_1,c_2,d)$, we define the center of the focal spot as the position of the maximum of $\mathbf y'\mapsto|F_{G^{\mathbf p}}(\mathbf y',\mathbf y)|$. Under the same hypotheses as in Theorem~\ref{thm:psf-D2}, the center of the focal spot is $\varphi_{\mathbf p}(\mathbf y)$, where the mapping
$\varphi_{\mathbf p}:D_2\to D_2'$ is given by
\[
\varphi_{\mathbf p}(\mathbf y)=(\varphi_{\mathbf p}(\mathbf y)^\perp,\varphi_{\mathbf p}(\mathbf y)^\shortparallel)=
\left(y^\perp \frac{dc_1+c_2(\varphi_{\mathbf p}(\mathbf y)^\shortparallel-d)}
{d^\star c_1^\star+c_2^\star(y^\shortparallel-d^\star)},d+\frac{c_2}{c_2^\star}(y^\shortparallel-d^\star)
+c_2\left(\frac{d^\star}{c_1^\star}-\frac{d}{c_1}\right)\right),
\]
\end{corollary}
\begin{remark}
In particular, if the supposed parameters coincide with the true
parameters, $\mathbf p=\mathbf p^\star$, then
$\varphi_{\mathbf p^\star}(\mathbf y)=\mathbf y$, and the layered PSF
focuses at the true position of the reflector.
\end{remark}
 
\begin{remark}
A corresponding expression was obtained in~\cite{articlequentin1}
for a reflector located in the first layer. The homogeneous-medium
expression is recovered from the formulas above when both media have
no first layer, that is, $d=d^\star=0$.
\end{remark}
\begin{figure}[H]
    \centering
    \includegraphics[width=0.5\textwidth]{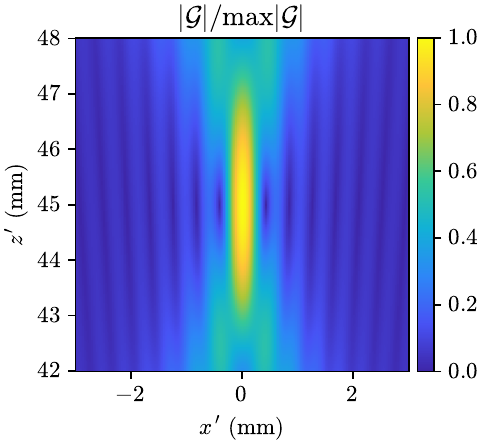}
    \caption{Modulus of the finite-aperture function $\mathcal G$ of Theorem~\ref{thm:psf-D2}, normalized by its maximum $|\mathcal G(0,0)|=2$, evaluated at the arguments $\bigl(u(\mathbf y'),v(\mathbf y')\bigr)$ of Theorem~\ref{thm:psf-D2} written in physical variables, and displayed as a function of the trial point $\mathbf y'=(x',z')$ (in mm). Matched case $\mathbf p=\mathbf p^\star$: $c_1=c_1^\star=1540$~m/s, $c_2=c_2^\star=1391.4$~m/s, $d=d^\star=30$~mm; reflector at $\mathbf y=(0,45)$~mm; half-aperture $L=20$~mm; single frequency $f=4$~MHz. At a single frequency, the axial extent of the spot only reflects the defocusing term $v$ (depth of field), not the axial resolution given by the bandwidth (Remark~\ref{rem:focal-size}).}    \label{fig:G}
\end{figure}
\begin{corollary} \label{cor:psf-near-focus}
For a trial point
$\mathbf y'=\varphi_{\mathbf p}(\mathbf y)+\bigl(\eta^{1/2}\Delta^\perp,\eta\Delta^{\shortparallel}\bigr)$, the
point-spread function $F_{G^{\mathbf p}}$ in the paraxial regime reads
\[
\begin{aligned}
F_{G^{\mathbf p}}(\mathbf y',\mathbf y)
={}&\frac{\tilde{L}^2}{4\pi^2}
\left(\frac{c_1c_2}{c_1+c_2}\right)^{\!2}
\left(\frac{c_1^\star c_2^\star}{c_1^\star+c_2^\star}\right)^{\!2}
\frac{1}{(c_2c_2^\star)^2}
\frac{1}{\tau_{\mathbf p}(\varphi_{\mathbf p}(\mathbf y)^\shortparallel)
\tau_{\mathbf p^\star}(y^\shortparallel)}
\\
&\times\int_{\tilde{\mathcal{BW}}}
 e^{i2\tilde{\omega}\Delta^{\shortparallel}/c_2}
 e^{i\tilde{\omega}\left(
 \frac{(\varphi_{\mathbf p}(\mathbf y)^\perp+\Delta^\perp)^2}
 {c_2(\varphi_{\mathbf p}(\mathbf y)^\shortparallel-d)+dc_1}
 -\frac{(y^\perp)^2}{c_2^\star(y^\shortparallel-d^\star)+d^\star c_1^\star}
 \right)}
\\
&\quad\times\mathcal G\!\left(
 -\frac{\tilde{\omega} \tilde{L}\Delta^\perp}
 {c_2(\varphi_{\mathbf p}(\mathbf y)^\shortparallel-d)+dc_1},
 \frac{\tilde{\omega} \tilde{L}^2}{2}\left[
 \frac{1}{c_2(\varphi_{\mathbf p}(\mathbf y)^\shortparallel-d)+dc_1}
 -\frac{1}{c_2^\star(y^\shortparallel-d^\star)+d^\star c_1^\star}
 \right]\right)^{\!2}\,d\tilde{\omega}+\mathcal O(\eta).
\end{aligned}
\]
In particular, for $\tilde{\mathcal{BW}}=[\widetilde{\omega}_c-B_p,\widetilde{\omega}_c+B_p]$, in the
narrowband regime $B_p\ll\widetilde{\omega}_c$, 
\[
\begin{aligned}
F_{G^{\mathbf p}}(\mathbf y',\mathbf y)
\simeq{}&\frac{\tilde{L}^2B_p}{2\pi^2}
\left(\frac{c_1c_2}{c_1+c_2}\right)^{\!2}
\left(\frac{c_1^\star c_2^\star}{c_1^\star+c_2^\star}\right)^{\!2}
\frac{1}{(c_2c_2^\star)^2}
\frac{1}{\tau_{\mathbf p}(\varphi_{\mathbf p}(\mathbf y)^\shortparallel)
\tau_{\mathbf p^\star}(y^\shortparallel)}
\\
&\times e^{i2\widetilde{\omega}_c\Delta^{\shortparallel}/c_2}
\operatorname{sinc}\!\left(\frac{2B_p\Delta^{\shortparallel}}{c_2}\right)
 e^{i\widetilde{\omega}_c\left(
 \frac{(\varphi_{\mathbf p}(\mathbf y)^\perp+\Delta^\perp)^2}
 {c_2(\varphi_{\mathbf p}(\mathbf y)^\shortparallel-d)+dc_1}
 -\frac{(y^\perp)^2}{c_2^\star(y^\shortparallel-d^\star)+d^\star c_1^\star}
 \right)}
\\
&\quad\times\mathcal G\!\left(
 -\frac{\widetilde{\omega}_c\tilde{L}\Delta^\perp}
 {c_2(\varphi_{\mathbf p}(\mathbf y)^\shortparallel-d)+dc_1},
 \frac{\widetilde{\omega}_c\tilde{L}^2}{2}\left[
 \frac{1}{c_2(\varphi_{\mathbf p}(\mathbf y)^\shortparallel-d)+dc_1}
 -\frac{1}{c_2^\star(y^\shortparallel-d^\star)+d^\star c_1^\star}
 \right]\right)^{\!2}.
\end{aligned}
\]
\end{corollary}
 
\begin{remark}[Size of the focal spot in the second layer]\label{rem:focal-size}
From the previous expression, the axial full width at half maximum,
in the scaled variables and with the quadratic approximation of the
sinc function, is
\[
\Delta^{\shortparallel}\simeq\sqrt{3}\,\frac{c_2}{B_p}.
\]
For $\Delta^{\shortparallel}=0$, when $\mathbf p$ is sufficiently close
to $\mathbf p^\star$ for the second argument of $\mathcal G$ to be
negligible at $\widetilde{\omega}_c$, the lateral full width at half maximum is
\[
\Delta^\perp\simeq2\sqrt{\frac32}\,
\frac{c_2\bigl(\varphi_{\mathbf p}(\mathbf y)^\shortparallel-d\bigr)+dc_1}
{\widetilde{\omega}_c\tilde{L}}.
\]
The factors $\sqrt3$ and $\sqrt{3/2}$ follow from the quadratic
approximations of $\operatorname{sinc}$ and $\operatorname{sinc}^2$,
respectively.
\end{remark}
 
\begin{remark}
For a general interface depth $d^\star>0$, these widths are consistent with the classical resolutions of pulse-echo imaging~\cite{Cloutier2021QUSPrimer}. The axial width is proportional to $c_2/B_p$, i.e.\ to the coherence length of the emitted pulse. In the matched case $\mathbf p=\mathbf p^\star$, introduce the effective depth
\[
z_{\mathrm{eff}}(y^\shortparallel):=(y^\shortparallel-d^\star)+\frac{c_1^\star}{c_2^\star}\,d^\star,
\qquad\text{so that}\qquad
c_2^\star(y^\shortparallel-d^\star)+d^\star c_1^\star=c_2^\star z_{\mathrm{eff}},
\quad
\tau_{\mathbf p^\star}(y^\shortparallel)=\frac{z_{\mathrm{eff}}}{c_2^\star}.
\]
In physical variables ($\omega_c=\widetilde\omega_c/\eta$, $L=\eta^{1/2}\tilde L$), the lateral width reads
\[
2\sqrt{\tfrac32}\,\frac{c_2^\star z_{\mathrm{eff}}}{\omega_c L}
=\frac{\sqrt6}{2\pi}\,\frac{\lambda_2\,z_{\mathrm{eff}}}{L},
\qquad \lambda_2:=\frac{2\pi c_2^\star}{\omega_c},
\]
which is, up to the constant, the usual Rayleigh criterion $\lambda z/a$ with the wavelength $\lambda_2$ of the second layer, the aperture $a=2L$ and the depth $z_{\mathrm{eff}}$. The effective depth is the depth at which a reflector in a homogeneous medium of speed $c_2^\star$ would produce the same wavefront curvature on the probe: the first layer counts as a thickness $(c_1^\star/c_2^\star)\,d^\star$.
The second argument of $\mathcal G$ quantifies the additional broadening caused by the defocusing when $\mathbf p\neq\mathbf p^\star$. In the particular case without first layer, $d=d^\star=0$, the point-spread function reduces to the homogeneous-medium expression of~\cite{articlequentin}, and $z_{\mathrm{eff}}=y^\shortparallel$.
\end{remark}
 
\begin{remark}[Focusing criterion: amplitude of the image ]
The amplitude of the image is the focusing criterion used throughout this work. 
Figure~\ref{fig:zoom_psf} illustrates this by varying only the supposed parameter $c_2$ used in the backpropagation, the other parameters being fixed. As $c_2$ departs from the true value $c_2^\star$, the focus of the PSF clearly shifts, 
its amplitude decreases, and its shape deforms into an elliptical pattern. 
 
\begin{figure}[h]
    \centering
    \includegraphics[width=0.9\textwidth]{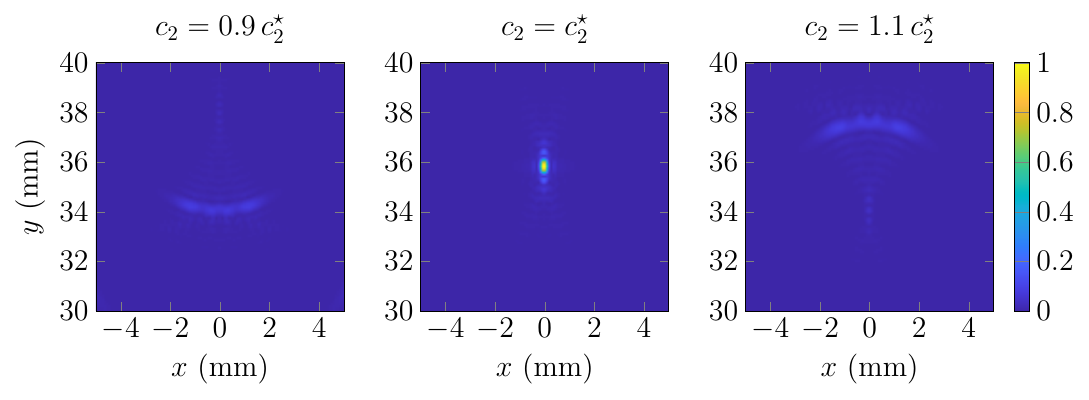}
    \caption{Modulus of the PSF $\mathbf y'\mapsto|F_{G^{\mathbf p}}(\mathbf y',\mathbf y)|$, $\mathbf p=(c_1,c_2,d)$, when varying only the supposed parameter $c_2$.}
    \label{fig:zoom_psf}
\end{figure}
\end{remark}
\subsection[Focusing criterion and uncertainty for the estimation of c2]{Focusing criterion and uncertainty for the estimation of $c_2$}
 
We can use the previous asymptotic expression of the PSF
to build an estimator of the speed of sound in the second layer. In this subsection, we assume that the second layer contains a quasi-point reflector located at an unknown position $\mathbf y\in D_2$, and that the parameters of the first layer have already been estimated as $\widehat c_1$ and $\widehat d$ from the interface contribution (Proposition~\ref{prop:focusing_c1} and Section~\ref{sec:algorithm}).
 
The procedure is the following. For each supposed value $c_2$, we set $\mathbf p=(\widehat c_1,c_2,\widehat d)$ and compute the layered image $\mathbf y'\mapsto\widetilde{\mathcal I}_{G^{\mathbf p}}(\mathbf y')$, that is, the imaging functional~\eqref{eq:general-imaging-functional} with kernel $\mathcal K=G^{\mathbf p}$, divided by the factor $\bigl(\widehat c_1/(\widehat c_1+c_2)\bigr)^2/\tau_{\mathbf p}\bigl((y')^\shortparallel\bigr)$, which is the part of the prefactor of $F_{G^{\mathbf p}}$ in Theorem~\ref{thm:psf-D2} that depends on $c_2$ (see also Remark~\ref{rem:prefactor}). We denote by $\widetilde F_{G^{\mathbf p}}$ the point-spread function compensated in the same way. If the reflector dominates the speckle in its neighborhood, the image is, at leading order and in this neighborhood, proportional to $\mathbf y'\mapsto\widetilde F_{G^{\mathbf p}}(\mathbf y',\mathbf y)$, with a multiplicative factor independent of $c_2$. We then maximize the modulus of the image with respect to $\mathbf y'$ in a window $W$ around the reflector, and we look for the value of $c_2$ that maximizes the result:
\[
\widehat c_2=\underset{c_2\in\mathcal C_2}{\operatorname{arg\,max}}\;\max_{\mathbf y'\in W}\bigl|\widetilde{\mathcal I}_{G^{(\widehat c_1,c_2,\widehat d)}}(\mathbf y')\bigr|.
\]
By Corollary~\ref{cor:mapping}, the maximum over $\mathbf y'$ is attained at the center of the focal spot $\varphi_{\mathbf p}(\mathbf y)$, so that this estimator is of the form~\eqref{eq:estimatorc2} below. Note that the position $\mathbf y$ of the reflector does not need to be known.
 
\begin{proposition}
\label{prop:estimation-c2}
Let $\mathcal C_2\subset(0,+\infty)$ be a neighborhood of $c_2^\star$.
Let $\mathbf y=\bigl(\eta^{1/2}y^\perp,y^\shortparallel\bigr)\in D_2,\; y^\shortparallel>d^\star$, and consider the following estimator for $c_2$:
\begin{align}\label{eq:estimatorc2}
\widehat c_2 =\underset{c_2\in\mathcal C_2}{\operatorname{arg\,max}}\left|\widetilde F_{G^{(\widehat c_1,c_2,\widehat d)}}\left(\varphi_{(\widehat c_1,c_2,\widehat d)}(\mathbf y),\mathbf y\right)\right|.
\end{align}
In the paraxial regime, at leading order in $\eta$, $\widehat c_2$ has the following expression
\[
\widehat c_2=\left(\frac{ d^\star c_1^\star +c_2^\star\bigl(y^\shortparallel-d^\star\bigr) -\widehat d\,\widehat c_1}{ \dfrac{y^\shortparallel-d^\star}{c_2^\star} +\dfrac{d^\star}{c_1^\star} -\dfrac{\widehat d}{\widehat c_1}}\right)^{1/2}. 
\]
 
\noindent If $\widehat c_1-c_1^\star\ll 1$ and $\widehat d-d^\star \ll1$,  this expression simplifies to
\begin{equation}\label{uncertainty_imcomplete_c2}
  \widehat c_2-c_2^\star = -\frac{ d^\star \left[ 1+\left(\dfrac{c_2^\star}{c_1^\star}\right)^2 \right]}{ 2\bigl(y^\shortparallel-d^\star\bigr)}\bigl(\widehat c_1-c_1^\star\bigr) -\frac{ c_1^\star-\dfrac{(c_2^\star)^2}{c_1^\star}}{2\bigl(y^\shortparallel-d^\star\bigr)}\bigl(\widehat d-d^\star\bigr).
\end{equation}
 
\end{proposition}
 
\begin{proof}
The compensated point-spread function $\widetilde F_{G^{\mathbf p}}$ depends on $c_2$ only through the phases and the arguments of $\mathcal G$ in~\eqref{eq:assymppsf}. Evaluating it at $\varphi_{(\widehat c_1,c_2,\widehat d)}(\mathbf y)$ cancels the fast phase and the first argument of $\mathcal G$.
Cancellation of its second argument is equivalent to the equation 
\[
\widehat d\,\widehat c_1+\widehat c_2^{\,2}\left(\frac{y^\shortparallel-d^\star}{c_2^\star}+\frac{d^\star}{c_1^\star}-\frac{\widehat d}{\widehat c_1}\right)-d^\star c_1^\star-c_2^\star\bigl(y^\shortparallel-d^\star\bigr)=0.
\]
Solving it for $\widehat c_2^{\,2}$, provided that the term accompanying $\widehat{c_2}^2$ is strictly positive, gives
\[
\widehat c_2^{\,2}
=\frac{ d^\star c_1^\star +c_2^\star\bigl(y^\shortparallel-d^\star\bigr) -\widehat d\,\widehat c_1}{ \dfrac{y^\shortparallel-d^\star}{c_2^\star} +\dfrac{d^\star}{c_1^\star} -\dfrac{\widehat d}{\widehat c_1}}.
\]
We now linearize the equation around $(\widehat c_1,\widehat c_2,\widehat d)= (c_1^\star,c_2^\star,d^\star)$. Using the derivative with respect to $\widehat c_1$,$\widehat c_2$ and $\widehat d$ evaluated at the true
parameters, the first-order Taylor expansion is
\[
\begin{aligned}
&d^\star\left[1+\left(\frac{c_2^\star}{c_1^\star}\right)^2\right]\bigl(\widehat c_1-c_1^\star\bigr)+2\bigl(y^\shortparallel-d^\star\bigr)\bigl(\widehat c_2-c_2^\star\bigr)+\left( c_1^\star- \frac{(c_2^\star)^2}{c_1^\star}\right)\bigl(\widehat d-d^\star\bigr)=\mathcal O\!\left(|\widehat c_1-c_1^\star|^2+|\widehat c_2-c_2^\star|^2+|\widehat d-d^\star|^2\right).
\end{aligned}
\]
Neglecting the second-order terms and solving for
$\widehat c_2-c_2^\star$, we obtain
\[
\begin{aligned}
\widehat c_2-c_2^\star
\simeq{}& -\frac{ d^\star \left[ 1+\left(\dfrac{c_2^\star}{c_1^\star}\right)^2 \right]}{ 2\bigl(y^\shortparallel-d^\star\bigr)}\bigl(\widehat c_1-c_1^\star\bigr)-\frac{ c_1^\star-\dfrac{(c_2^\star)^2}{c_1^\star}}{ 2\bigl(y^\shortparallel-d^\star\bigr)}\bigl(\widehat d-d^\star\bigr).
\end{aligned}
\]
\end{proof}
 
\begin{remark}
The  estimator \eqref{eq:estimatorc2} is a focusing criterion: the phase mismatch is
cancelled when the second argument of $\mathcal G$ vanishes, and
$|\mathcal G(0,0)|=2$ is its maximal modulus. In particular, when
$\widehat c_1=c_1^\star$ and $\widehat d=d^\star$, the previous expression
gives $\widehat c_2= c_2^\star$.
\end{remark}
 
\begin{remark}[Resolution of the estimator for $c_2$]\label{remark:resolution_c2}
The previous expression \eqref{eq:assymppsf} also gives the characteristic width of the peak of
\[
c_2\longmapsto\left|\widetilde F_{G^{(\widehat c_1,c_2,\widehat d)}}\left(\varphi_{(\widehat c_1,c_2,\widehat d)}(\mathbf y),\mathbf y\right)\right|.
\]
 To determine this width, we linearize the second argument of $\mathcal G$ around $c_2=c_2^\star$, with $\widehat c_1=c_1^\star$ and $\widehat d=d^\star$. We obtain
\[
\begin{aligned}
&\frac{\widetilde{\omega}_c\tilde{L}^2}{2}\left[\frac{1}{d^\star c_1^\star+\displaystyle\frac{c_2^2}{c_2^\star}\bigl(y^\shortparallel-d^\star\bigr)}-\frac{1}{d^\star c_1^\star+c_2^\star\bigl(y^\shortparallel-d^\star\bigr)}\right]=-\frac{\widetilde{\omega}_c\tilde{L}^2\bigl(y^\shortparallel-d^\star\bigr)}{\left[d^\star c_1^\star+c_2^\star\bigl(y^\shortparallel-d^\star\bigr)\right]^2}\bigl(c_2-c_2^\star\bigr)+\mathcal O\left(\bigl(c_2-c_2^\star\bigr)^2\right).
\end{aligned}
\]
At the mapped point, the residual transverse phase is
$i\widetilde{\omega}\Bigl[\frac{\bigl(\varphi_{\mathbf p}(\mathbf y)^\perp\bigr)^2}{c_2\bigl(\varphi_{\mathbf p}(\mathbf y)^\shortparallel-d\bigr)+dc_1}-\frac{(y^\perp)^2}{c_2^\star(y^\shortparallel-d^\star)+d^\star c_1^\star}\Bigr]$. For $\widehat c_1=c_1^\star$ and
$\widehat d=d^\star$, the mapping gives in this phase,
\[
\frac{
(y^\perp)^2(y^\shortparallel-d^\star)
}{
c_2^\star
\left[
d^\star c_1^\star
+c_2^\star(y^\shortparallel-d^\star)
\right]^2
}
\left[c_2^2-(c_2^\star)^2\right].
\]
Integrating this phase over the frequency band
produces a sinc factor, whose argument satisfies
\[
\begin{aligned}
&
\frac{
2B_p(y^\shortparallel-d^\star)(y^\perp)^2
}{
\left[
d^\star c_1^\star
+c_2^\star(y^\shortparallel-d^\star)
\right]^2}(c_2-c_2^\star)+
O\!\left((c_2-c_2^\star)^2\right).
\end{aligned}
\]
Comparing the absolute values of the two linear coefficients gives the
ratio $2B_p(y^\perp)^2/(\widetilde{\omega}_c\widetilde L^2)$. Consequently, if
\[
\frac{2B_p(y^\perp)^2}{\widetilde{\omega}_c\widetilde L^2}\ll1,
\]
the sinc remains close to one on the speed scale where the second
argument of $\mathcal G$ is of order one. For $y^\perp=0$, the sinc
factor is identically one. Thus, provided the other amplitude factors
vary slowly across the peak, its characteristic width is controlled
by $\mathcal G$. Taking the interval where the absolute value of its
second argument is at most one gives the characteristic relative width
\begin{equation}
\label{eq:c2-intrinsic-width}
\frac{\Delta c_2}{c_2^\star}\sim
\frac{2\left[d^\star c_1^\star+c_2^\star\bigl(y^\shortparallel-d^\star\bigr)\right]^2}{\widetilde{\omega}_c\widetilde L^2c_2^\star\bigl(y^\shortparallel-d^\star\bigr)}.
\end{equation}
The factor $2$ comes from taking the full characteristic interval on
both sides of $c_2^\star$; it is not an exact FWHM coefficient.
\end{remark}

\begin{remark}
Combining the previous characteristic \eqref{eq:c2-intrinsic-width} width with the uncertainty
in the first-stage estimates gives
\[
\begin{aligned}
\Delta c_2
\lesssim{}&
\frac{
2\left[
d^\star c_1^\star
+c_2^\star\bigl(y^\shortparallel-d^\star\bigr)
\right]^2
}{
\widetilde{\omega}_c\tilde{L}^2\bigl(y^\shortparallel-d^\star\bigr)
}
+
\frac{
d^\star
\left[
1+\left(\dfrac{c_2^\star}{c_1^\star}\right)^2
\right]
}{
2\bigl(y^\shortparallel-d^\star\bigr)
}
\Delta c_1
+
\frac{
\left|
c_1^\star-\dfrac{(c_2^\star)^2}{c_1^\star}
\right|
}{
2\bigl(y^\shortparallel-d^\star\bigr)
}
\Delta d.
\end{aligned}
\]
The first term is the intrinsic characteristic resolution
obtained in the previous remark.
The last two terms describe the uncertainty in the location
of the maximum inherited from the first stage.
\end{remark}
 
\begin{remark}[Quantitative justification of the sequential strategy and interpretation]
We can clearly see with the last formula that the second-stage estimation is not independent of the first-stage estimates. In particular, the errors in $\widehat c_1$ and $\widehat d$ are amplified by the factor $(y^\shortparallel-d^\star)^{-1}$. Therefore, reflectors located close to the interface provide little information about $c_2$, and small errors in $\widehat c_1$ or $\widehat d$ may produce a large error in $\widehat c_2$.
\end{remark}

In medical ultrasound images, isolated point  reflectors such as the one assumed in this subsection are generally not available. In the next subsection, we no longer assume the presence of a point  reflector, but only that of the subwavelength scatterers of the microstructure, and we show that the same focusing criterion can be evaluated on the speckle part of the image.
 
\subsection{Focusing criterion in the speckle}
 
From Proposition~\ref{prop:estimation-c2}, the speed of sound in the second
layer can be estimated by maximising the amplitude of the point spread function in the second layer.  However,  in medical ultrasound,  the image mostly consists of speckle due to the fact that the backscattered field is produced by a large number of unresolved (subwavelength) scatterers.  Therefore it is not so easy to recover directly the point spread function on the image, as there are no isolated strong scatterers.  
In  \cite{articlequentin},  inspired by methods developed in~\cite{bureau2024reflection} the authors gave a practical way to maximise the amplitude of the point spread function in the speckle part of the image for a medium with homogeneous effective speed of sound. 
They showed that, under stationarity, ergodicity, and scale-separation assumptions on the microstructure, the second-order statistics of the image at $\varphi_\mathbf p (\mathbf y_2)$ are proportional to the integral of the squared modulus of the PSF around the physical point contributing to the image $\mathbf y_2$.
 
We give here a straightforward extension of this method to the two layered medium case. 
 
We first need to introduce, as in~\cite{articlequentin}, the notion of \emph{contributing spot}.
\begin{definition}[Contributing spot]
\label{def:contributing-spot}
Let $0<\delta<1$, let $\mathbf p=(\widehat c_1,c_2,\widehat d)$, and let $\mathbf y_2\in D_2$ be a fixed point of the second layer such that $\varphi_{\mathbf p}(\mathbf y_2)\in D_2'$. We denote by
$\mathbf y'_2(c_2):=\varphi_{\mathbf p}(\mathbf y_2)$ the center of the corresponding focal spot (Corollary~\ref{cor:mapping}). A contributing spot at tolerance $\delta$ is a
neighborhood $D^{\mathbf p}_{2,\delta}(\mathbf y_2)\subset D_2$
of $\mathbf y_2$ such that
\[
\int_{D_2\setminus D^{\mathbf p}_{2,\delta}(\mathbf y_2)}
\left|F_{G^{\mathbf p}}(\mathbf y'_2(c_2),\mathbf y)\right|^r\,d\mathbf y
\leq
\delta
\int_{D_2}
\left|F_{G^{\mathbf p}}(\mathbf y'_2(c_2),\mathbf y)\right|^r\,d\mathbf y,
\qquad r\in\{1,2\}.
\]
The condition with $r=1$ controls the contribution
to the imaging functional, while the condition with
$r=2$ controls the PSF energy entering its second moment.
\end{definition}
 
\begin{theorem}[Virtual guide star in a layered medium]\label{thm:virtual-guide-star}
For $\mathbf y'\in D_2'$, let the speckle contribution to the layered imaging functional be written as
\[
\mathcal I_{G^{\mathbf p}}(\mathbf y')=\int_{D_2}\bigl(n^{(2)}_\varepsilon(\mathbf y)-n_2^\star\bigr)F_{G^{\mathbf p}}(\mathbf y',\mathbf y)\,d\mathbf y,\qquad\mathbf p=(\widehat c_1,c_2,\widehat d).
\]
For $\mathbf y_2\in D_2$, we denote $\mathbf y'_2(c_2)=\varphi_{\mathbf p}(\mathbf y_2).$ Then, at leading order in $\varepsilon$ in the homogenization and paraxial regimes,
\[
\mathbb E\left[\left|\mathcal I_{G^{\mathbf p}}\bigl(\mathbf y'_2(c_2)\bigr)\right|^2\right]
=
\varepsilon^2\left(\int_{\mathbb R^2}C(\mathbf s)\,d\mathbf s\right)\int_{D_{2,\delta}^{\mathbf p}(\mathbf y_2)}\left|F_{G^{\mathbf p}}\bigl(\mathbf y'_2(c_2),\mathbf y\bigr)\right|^2\,d\mathbf y+o(\varepsilon^2),
\]
Here $C=C_{22}$ is the covariance of the centered
contrast in the second layer, and
$D^{\mathbf p}_{2,\delta}(\mathbf y_2)$ is the contributing
spot introduced in Definition~\ref{def:contributing-spot}.
Restricting the PSF energy integral to this region
introduces a relative truncation error bounded by $\delta$.
\end{theorem}
This theorem shows that the expected speckle intensity is proportional to the integral of the squared modulus of the layered PSF over the contributing spot. The proof is a direct extension of that of Lemma 4.7 in~\cite{articlequentin}.

\section{Estimating the effective parameters of each layer}\label{sec:algorithm}
In this section, we present the sequential estimation of $p^\star$, in two steps. First, we estimate simultaneously the effective speed of sound in the first layer and the interface position from the interface contribution to the free-space imaging functional. Secondly, using the speckle based criterion introduced in~\cite{articlequentin} and~\cite{lambert2020reflection}, we estimate the effective speed of sound in the second layer. 
 
When the backpropagation parameters coincide with the true effective
parameters, namely $\mathbf p=\mathbf p^\star$, the travel times predicted by the backpropagation model coincide with
the physical travel times. The phases then cancel out and the point-spread
function produces a sharply focused peak (Corollary~\ref{cor:psf-near-focus}) at the point of \(D'\)
corresponding to the physical position \(\mathbf y\in D\).
 
If the effective background is misspecified, for instance because of
an incorrect sound speed or an incorrect interface position, the
predicted travel times are biased. Consequently, the physical domain
\(D\) and the imaging domain \(D'\) do not coincide, resulting in a
displacement and broadening of the point-spread function. This
dependence of the focusing quality on \(\mathbf p\) will be used to
estimate the true effective parameters \(\mathbf p^\star\).
\subsection{Estimating the interface and the speed of sound of the first layer}
Based on Proposition~\ref{prop:focusing_c1}, we jointly estimate $c_1^\star$ and $d^\star$
by maximising the amplitude of the free-space image of the interface on a small set
$X$ of vertical lines $x=x_0$, $x_0\in X$.\\
For each supposed value $c_1$, we compute the image $\mathcal I_{\Gamma^{k}}(\cdot\,;c_1)$ given by
the imaging functional with the free-space Green's function $\Gamma^{k}$, $k=\omega/c_1$, and localize
the interface by maximizing its amplitude over the depth and over the lines of $X$:
\[
\check d(c_1)=\underset{z'}{\operatorname{arg\,max}}\;\max_{x_0\in X}
\left|\mathcal I_{\Gamma^{k}}\bigl((x_0,z');c_1\bigr)\right|.
\]
By Remark~\ref{rem:time-of-flight}, $\check d(c_1)=c_1T_\Sigma$.
We then select the speed which maximizes the response at the corresponding estimated interface depth:
\[
J_1(c_1):=\max_{x_0\in X}\left|\mathcal I_{\Gamma^{k}}\bigl((x_0,\check d(c_1));c_1\bigr)\right|,
\qquad
\widehat c_1=\underset{c_1}{\operatorname{arg\,max}}\;J_1(c_1),
\qquad \widehat d=\check d(\widehat c_1).
\]
A few lines are enough. The interface is horizontal, and by Remark~\ref{remark:G} its
contribution is reconstructed coherently over a lateral window of width $L$.
Proposition~\ref{prop:focusing_c1} is stated on the axis; for $|x_0|\ll L$, the first
argument of $\mathcal G_\Sigma$ at $(x_0,c_1T_\Sigma)$ satisfies
$u/w=2(c_1^\star)^2x_0/(\tilde L c_1^2)=\mathcal O(x_0/L)$, so that the criterion is
unchanged at leading order in $x_0/L$ on each line of $X$. Taking the maximum over several
lines makes the estimate less sensitive to local perturbations of the image of the interface.
In Section~\ref{sec:numerical}, $X=\{\pm1,\pm2,\dots,\pm5\}$~mm.

\subsection{Estimation of the sound speed in the second layer}
The idea here is to estimate $c_2$ by maximising the amplitude of the PSF via the
maximisation of the variance of the speckle in the second layer (see
Theorem~\ref{thm:virtual-guide-star}).
In practice, however, only one realization of the random medium is available, so the
ensemble average cannot be evaluated directly.
We assume that the speckle intensity is locally stationary
over the sampling neighborhood. In particular, at leading
order,
\[
\mathbb E\!\left[
\left|
\mathcal I_{G^{\mathbf p}}
(\mathbf y'_2(c_2)+\Delta\mathbf y')
\right|^2
\right]
\simeq
\mathbb E\!\left[
\left|
\mathcal I_{G^{\mathbf p}}(\mathbf y'_2(c_2))
\right|^2
\right].
\]
This local approximation requires the contributing
regions to remain inside $D_2$ and the PSF amplitude
and shape to vary negligibly over the sampling neighborhood.
 
For each supposed value of $c_2$, we choose shifted pixels
$\{\mathbf y'_2(c_2)+\Delta\mathbf y'_i\}_{i=1}^{N_\Delta}$
within this neighborhood. Their intensities,
\[
X_i:=
\left|
\mathcal I_{G^{\mathbf p}}
(\mathbf y'_2(c_2)+\Delta\mathbf y'_i)
\right|^2,
\]
must also be sufficiently weakly correlated.
Indeed,
\[
\operatorname{Var}\!\left(
\frac{1}{N_\Delta}\sum_{i=1}^{N_\Delta}X_i
\right)
=
\frac{1}{N_\Delta^2}
\sum_{i,j=1}^{N_\Delta}
\operatorname{Cov}(X_i,X_j).
\]
When this variance is small relative to the squared
mean intensity, spatial averaging provides an
approximation of the ensemble second moment,
\[
\mathbb E\left[\left|\mathcal I_{G^{\mathbf p}}\bigl(\mathbf y'_2(c_2)\bigr)\right|^2\right]
\approx\frac{1}{N_\Delta}\sum_{i=1}^{N_\Delta}
\left|\mathcal I_{G^{\mathbf p}}\bigl(\mathbf y'_2(c_2)+\Delta\mathbf y'_i\bigr)\right|^2.
\]
\paragraph{Choice of the shifts.}
The correlation length of the speckle is the size of the focal spot (Remark~\ref{rem:focal-size}); in physical variables, it is $\sqrt3\,c_2/B$ in the axial direction, with $B$ the half-bandwidth, and $2\sqrt{3/2}\,c_2 z_{\mathrm{eff}}/(\omega_c L)$ in the lateral direction. In the configuration of Section~\ref{sec:numerical}, at the depth of the anchor $\mathbf y_2=(-6,24)$~mm, this gives about $0.38$~mm and $0.31$~mm. The sampling neighborhood must contain many such speckle grains, so that the spatial average approximates the ensemble second moment, while remaining inside the reconstructed second layer and small enough for the amplitude and the shape of the PSF to vary little over it. We take $N_\Delta=625$ shifts on a regular $25\times25$ grid of the square $[-4\lambda_2,4\lambda_2]^2$, with $\lambda_2=c_2/f_c\simeq0.46$~mm and $f_c=3$~MHz, that is, a $3.7$~mm$\,\times\,3.7$~mm patch sampled with a step $\lambda_2/3\simeq0.15$~mm. The patch contains about $120$ speckle grains. Neighboring shifts, about half a grain apart, give correlated intensities $X_i$, so the statistical accuracy of the average is governed by the number of grains rather than by $N_\Delta$. For every candidate $c_2$, all the points of the patch lie below the reconstructed interface $z=\widehat d$, at a distance of about $4$~mm.

Therefore, the practical estimator of the second-layer speed of sound is
\[
\widehat c_2
=
\underset{c_2\in\mathcal C_2}{\operatorname{arg\,max}}\;\frac{1}{N_\Delta}\sum_{i=1}^{N_\Delta}
\left|\mathcal I_{G^{(\widehat c_1,c_2,\widehat d)}}\bigl(\mathbf y'_2(c_2)+\Delta\mathbf y'_i\bigr)\right|^2.
\]
 
Thus, the speckle variance provides an experimentally accessible measurement of the
layered PSF energy, and the effective speed $\widehat c_2$ is identified as the supposed
speed that produces the most contrasted speckle response.
 
\begin{remark}[Compensation of the prefactor]\label{rem:prefactor}
In Theorem~\ref{thm:psf-D2}, the part of the prefactor of $F_{G^{\mathbf p}}$ that
depends on the supposed parameters $\mathbf p$ is
\[
\Bigl(\frac{c_1}{c_1+c_2}\Bigr)^{2}\frac{1}{\tau_{\mathbf p}(z')}.
\]
It depends on $c_2$, so maximizing the speckle intensity in $c_2$ also maximizes the prefactor, which biases $\widehat c_2$. In practice, we remove this bias by dividing the image
by it; we denote by $\widetilde{\mathcal I}_{G^{\mathbf p}}(\mathbf y')$ the compensated imaging functional and by $\widetilde F_{G^{\mathbf p}}$ the compensated point-spread function.
 
But, for the one layer case, there is no such bias for $c_1$, we can see it in Theorem~\ref{thm:interface}, the prefactor
$c/(\omega z')$ evaluated on the reconstructed interface $z'=cT_\Sigma$ equals
$1/(\omega T_\Sigma)$, which does not depend on $c$.
\end{remark}

\subsection{Algorithm}
The two steps are summarized in Algorithm~\ref{alg:sequential}.
 
\begin{algorithm}[H]
\caption{Sequential estimation of $\mathbf p^\star=(c_1^\star,c_2^\star,d^\star)$}
\label{alg:sequential}
\begin{algorithmic}[1]
\Require data $M(\mathbf x_r,\mathbf x_e;\omega)$; grids $\mathcal C_1$, $\mathcal C_2$ of
supposed speeds and $\mathcal D$ of depths; set $X$ of lateral positions; anchor
$\mathbf y_2\in D_2$; image shifts $\{\Delta\mathbf y'_i\}_{i=1}^{N_\Delta}$
\Statex \textbf{Step 1: first layer and interface}
\For{$c_1\in\mathcal C_1$}
  \State $\check d(c_1)\gets\operatorname*{arg\,max}_{z'\in\mathcal D}\max_{x_0\in X}
  \bigl|\mathcal I_{\Gamma^{k}}\bigl((x_0,z');c_1\bigr)\bigr|$
  \State $J_1(c_1)\gets\max_{x_0\in X}\bigl|\mathcal I_{\Gamma^{k}}\bigl((x_0,\check d(c_1));c_1\bigr)\bigr|$
\EndFor
\State $\widehat c_1\gets\operatorname*{arg\,max}_{c_1\in\mathcal C_1}J_1(c_1)$, \quad
$\widehat d\gets\check d(\widehat c_1)$
\Statex \textbf{Step 2: second layer}
\For{$c_2\in\mathcal C_2$}
  \State $\mathbf p\gets(\widehat c_1,c_2,\widehat d)$, \quad
  $\mathbf y'_2(c_2)\gets\varphi_{\mathbf p}(\mathbf y_2)$
  \Comment{Corollary~\ref{cor:mapping}}
  \For{$i=1,\dots,N_\Delta$}
    \State $X_i\gets\bigl|\widetilde{\mathcal I}_{G^{\mathbf p}}\bigl(\mathbf y'_2(c_2)+\Delta\mathbf y'_i\bigr)\bigr|^2$
  \EndFor
  \State $J_2(c_2)\gets\frac{1}{N_\Delta}\sum_{i=1}^{N_\Delta}X_i$
\EndFor
\State $\widehat c_2\gets\operatorname*{arg\,max}_{c_2\in\mathcal C_2}J_2(c_2)$
\State \Return $(\widehat c_1,\widehat c_2,\widehat d)$
\end{algorithmic}
\end{algorithm}

\section{Numerical results}\label{sec:numerical}
 
In this section, we assess the proposed sequential estimation strategy on
realistic simulated data.
The goal is to validate, beyond the asymptotic model, the recovery of the
effective sound speeds and of the interface position from simulated ultrasound
data in a random multiscale bilayer medium.
 
\subsection{Numerical simulations}
\begin{figure}[H]
    \centering
    \includegraphics[scale=0.93]{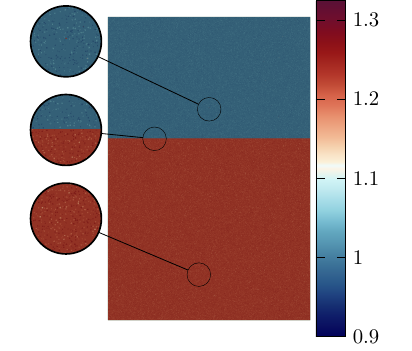}
    \hspace{-0.06\textwidth}
    \includegraphics[scale=0.93]{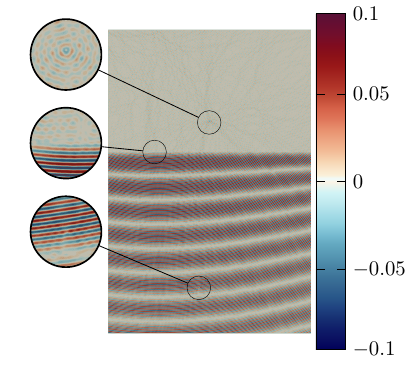}
    \hspace{-0.05\textwidth}
    \includegraphics[scale=0.93]{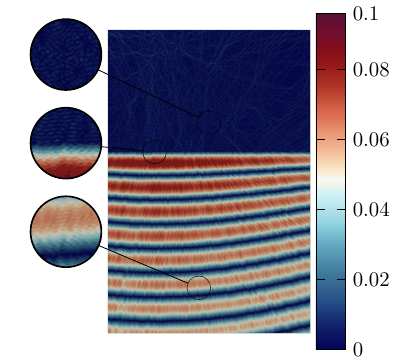}
    \caption{
      Simulated bilayer medium: refractive index $n_\varepsilon$ (left), real part (middle) and modulus (right) of the scattered field $u_\varepsilon^s$. The panels are zooms around the interface and around the two point  reflectors located at $(0,13.5)$~mm and $(-1.5,38.25)$~mm, which can barely be distinguished.
    }
    \label{fig:simulatedmedium}
\end{figure}

In this subsection, we describe the simulated random bilayer medium and the finite element solver used to generate the measurements (Figure~\ref{fig:simulatedmedium}).\\
The computational domain of size $30\,\mathrm{mm} \times 45\,\mathrm{mm}$ consists of
a bilayer medium containing randomly distributed small penetrable circular scatterers.
The scatterers, whose centers are generated by a Matérn hard-core spatial
process in each layer, are of radius $\varepsilon r_0 = 38.5\,\mu\mathrm{m}$ and
their total number is $59\,517$ ($20\,306$ and $39\,211$ in the top and bottom
layers respectively).
The refractive index inside the scatterers follows a normal law centered on the
value of the background in both layers, $n^{(1)}=1$ (top) and $n^{(2)}=1.225$
(bottom), with standard deviation $0.025$.
In addition, we added two reflectors at $(0,13.5)$ and
$(-1.5,38.25)$ expressed in $\mathrm{mm}$, with a stronger contrast in the
refractive index compared to the background ($n=1.25$ and $n=1.475$
respectively), to serve as virtual guide star.
The top and bottom layers have effective sound speed
$c_1^\star=c_m=1\,540\,\mathrm{m/s}$ and $c_2^\star=1\,391.4\,\mathrm{m/s}$
respectively, and their interface is at a depth of $d^\star=18\,\mathrm{mm}$.
 
We consider the scattering of $N_p=41$ regularized point-source waves uniformly
distributed along the acquisition line $\mathcal{P}=[-L,L]\times\{0\}$,
for $141$ frequencies uniformly distributed in the range
$\mathcal{BW}=[2,4]\,\mathrm{MHz}$.
A regularized point-source wave at $\mathbf{x}_e \in \mathcal{P}$ is an
approximation of $\Gamma^{k_0}$ that can be obtained numerically by approximating
the Dirac distribution in~\eqref{eq:helmholtz_free_space} by
$$
  \mathbf{x} \mapsto 10^{7}
  \operatorname{exp}\left(
    -10^3\frac{|\mathbf{x}-\mathbf{x}_e|_{2}^{2}}{2\lambda_{\min}^{2}} 
  \right),
  \qquad\text{with }\lambda_{\min}=0.385\,\mathrm{mm}.
$$
The total field is measured at $161$ uniformly distributed points
located also on $\mathcal{P}$.
To obtain the scattered field we run two simulations: one with
the random multiscale refractive index $n_\varepsilon$ given
in~\eqref{eq:refractiveindex};
and a second one with refractive index constant equal to $1$ in the whole
computational domain.
The second simulation allows to evaluate the incident field $u^\mathrm{i}$ due
to the regularized point-sources defined above, so that the difference with the measurements from the first
simulation gives access to the scattered field $u_\varepsilon^s$.
 
The numerical simulations were performed with the finite element software
FreeFem++~\cite{Hecht2012}.
The same mesh is used for all frequencies, it is fine enough to resolve the
small scatterers and a perfectly matched layer (with a width of
$0.77\,\mathrm{mm}$) is added around the domain to avoid spurious reflections
at the boundary.
To reduce pollution, we use $\mathbb{P}_{3}$-Lagrange finite elements, leading
to approximately $19$ million degrees of freedom.
The linear systems obtained are challenging to solve, so we use a two-level
overlapping domain decomposition preconditioner with $320$ subdomains
and a spectral coarse space as described in~\cite{Parolin2026}.
For each frequency and each source, the GMRES iterative solver converged in
$8$ to $12$ iterations.
On $5$ cluster nodes equipped with two Cascade Lake Intel Xeon 5218, 16 cores
@2.4GHz, this amounts to less than $5\,\mathrm{s}$, after $160\,\mathrm{s}$ of
setup.
 
Figure~\ref{fig:simulatedmedium} shows the refractive index of the medium
together with the real part and modulus of the scattered field.
The interface is clearly visible in the scattered field.
 
\subsection{Sequential estimation}
\begin{figure}[H]
    \centering
    \includegraphics[width=0.52\textwidth]{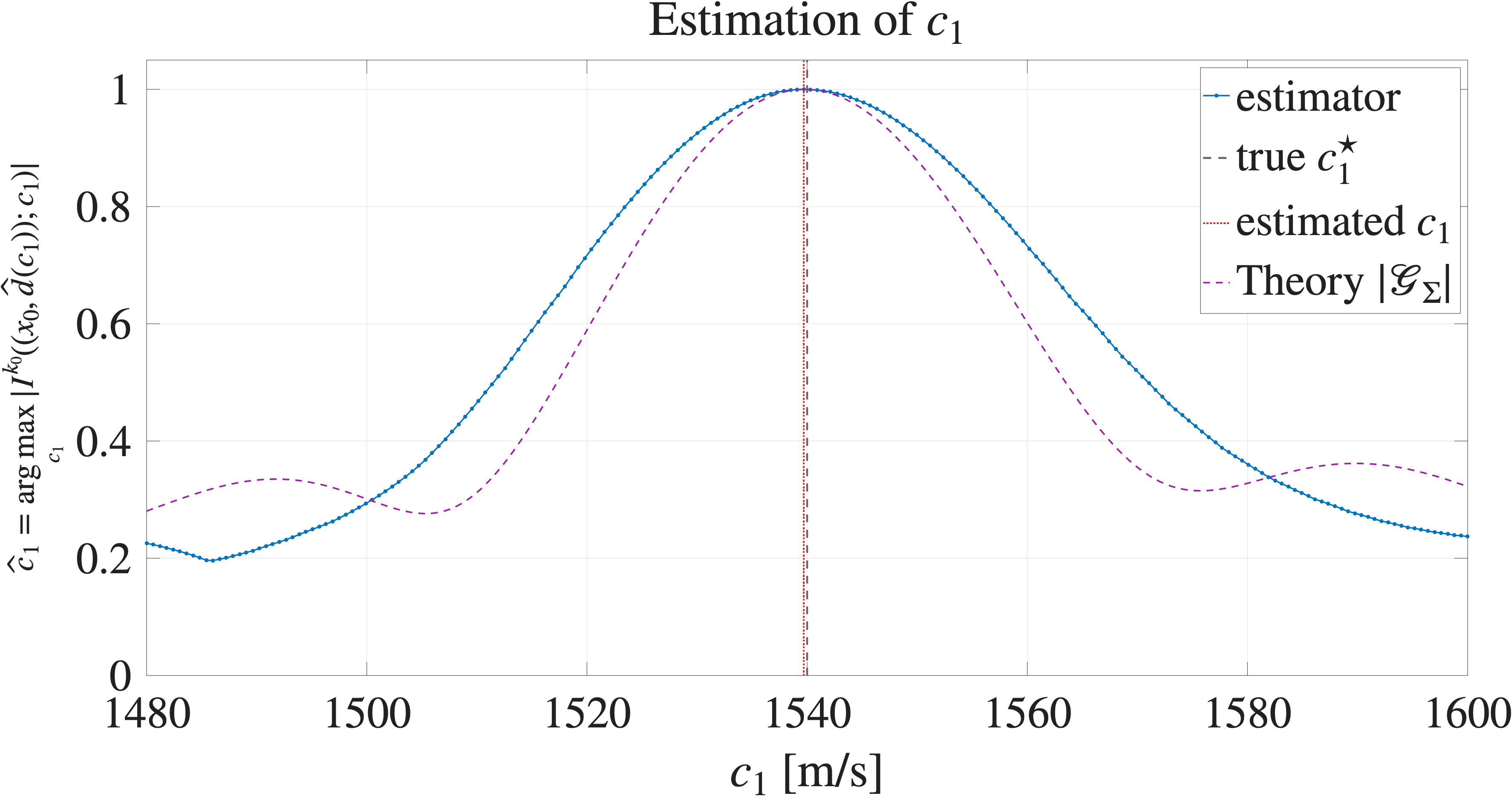}
    \hfill
    \includegraphics[width=0.52\textwidth]{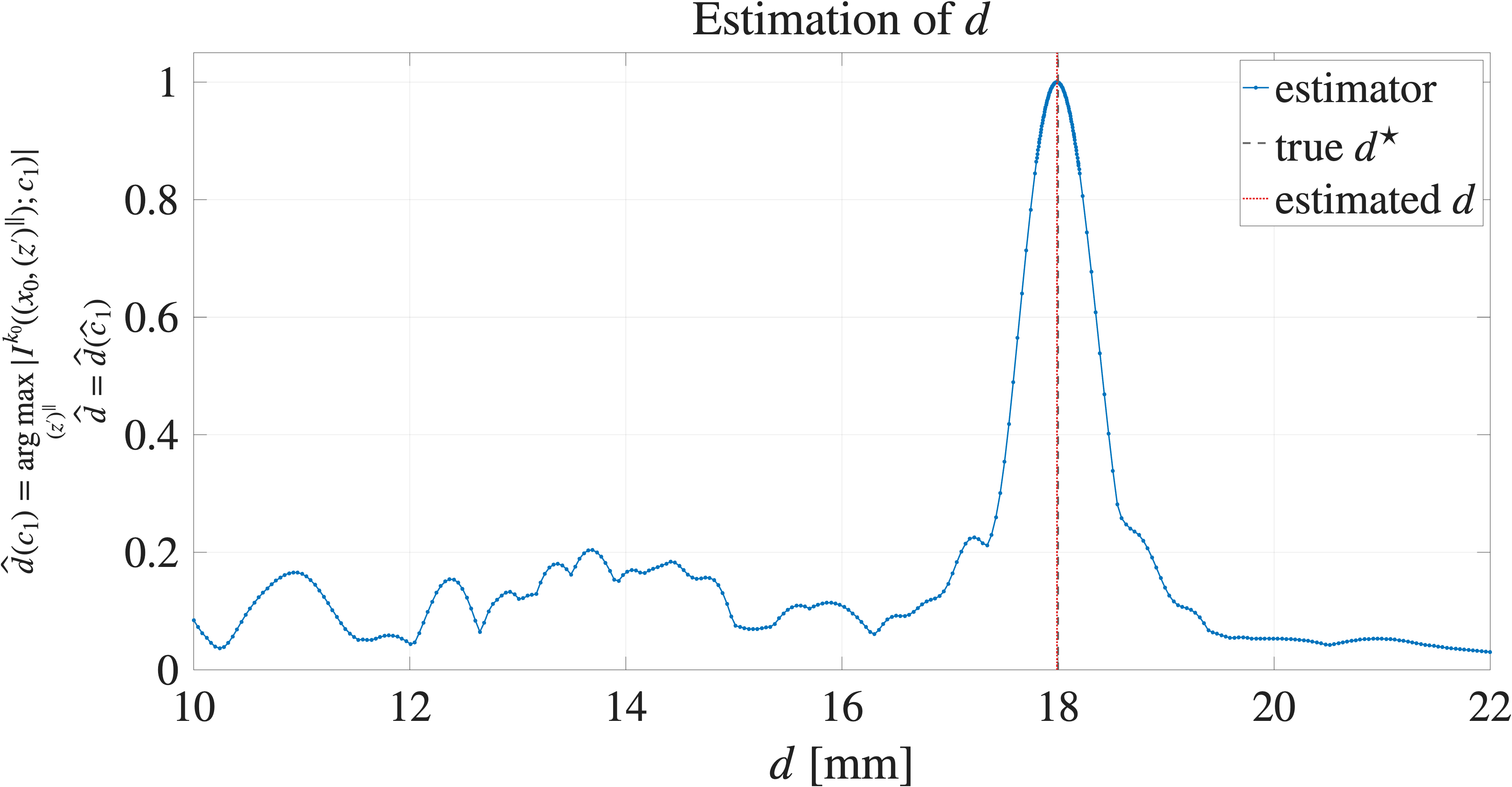}
    \caption{First step of the sequential estimation procedure, with $X=\{\pm1,\dots,\pm5\}$~mm.
    Top: $c_1\mapsto J_1(c_1)=\max_{x_0\in X}\bigl|\mathcal I_{\Gamma^{k}}((x_0,\check d(c_1));c_1)\bigr|$.
    Bottom: $d\mapsto\max_{c_1}\max_{x_0\in X}\bigl|\mathcal I_{\Gamma^{k}}((x_0,d);c_1)\bigr|$.
    Each curve is normalized by its maximum.}
    \label{fig:step1}
\end{figure}

\begin{figure}[H]
    \centering
    \includegraphics[width=0.52\textwidth]{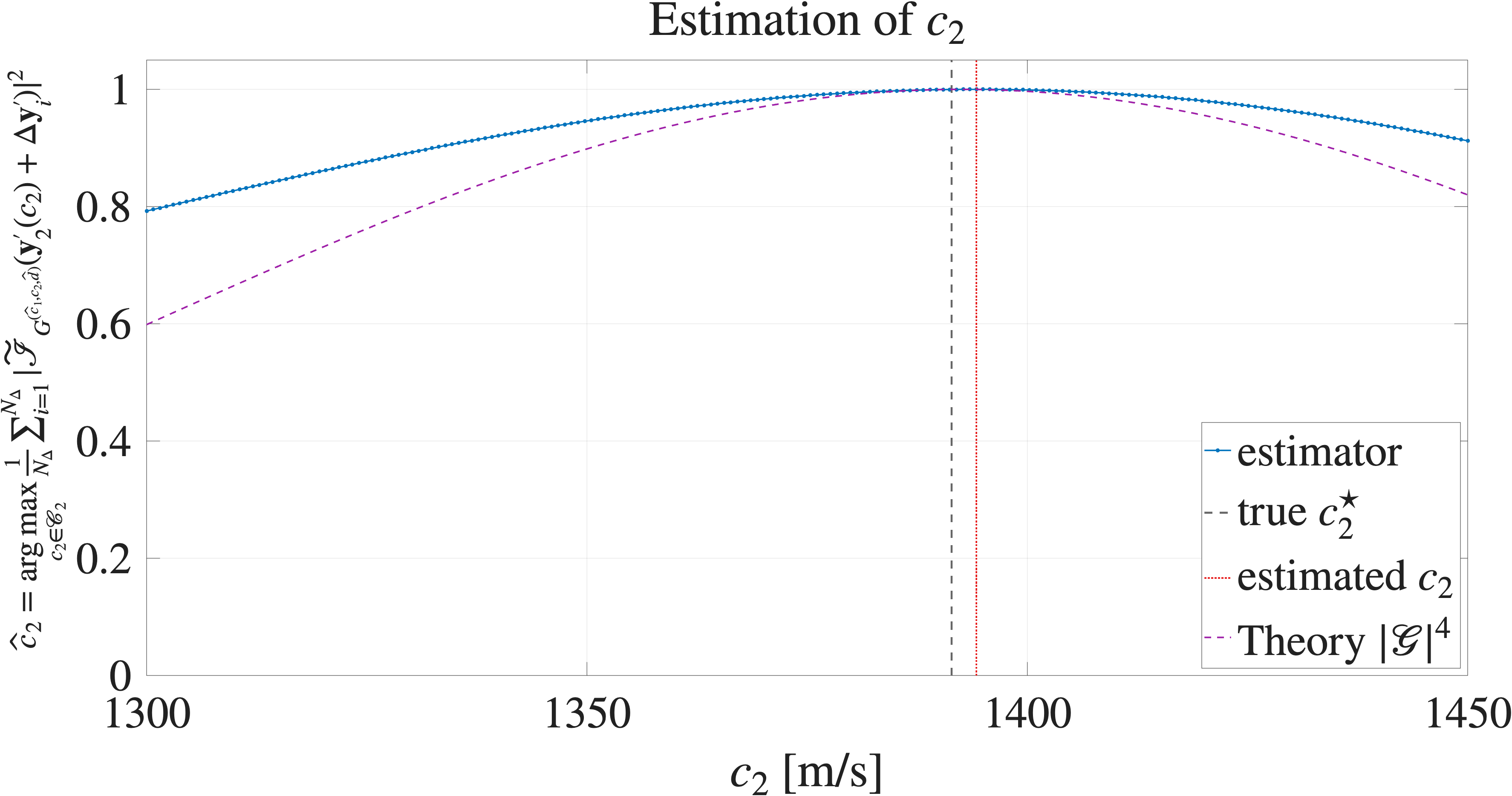}
    \caption{Second step of the sequential estimation procedure:
    $c_2\mapsto\frac{1}{N_\Delta}\sum_{i=1}^{N_\Delta}
    |\mathcal I _{G^{(\widehat c_1,c_2,\widehat d)}}(\mathbf y'_2(c_2)+\Delta\mathbf y'_i)|^2$.}
    \label{fig:step2}
\end{figure}

We apply the two steps of Section~\ref{sec:algorithm} to the simulated data. We first estimate $(c_1^\star,d^\star)$ (Figure~\ref{fig:step1}), then $c_2^\star$ (Figure~\ref{fig:step2}), and compare the criteria with the theoretical profiles $|\mathcal G_\Sigma|$ and $|\mathcal G|$.
\paragraph{First step: estimate the speed of sound in the first layer and the interface.} We first apply the interface-based step of the sequential reconstruction procedure. This step estimates the effective sound speed in the first layer,  $c_1^\star$, together with the interface depth $d^\star$. The corresponding criteria are displayed in Figure~\ref{fig:step1}.
The maximum of the criterion with respect to $c_1$ is located close to the true value. The recovered value, $\widehat c_1=1539.6985\,\mathrm{m/s}$,  differs from $c_1^\star=1540\,\mathrm{m/s}$ by $0.301508\,\mathrm{m/s}$, corresponding to a relative error of approximately $0.0196\%$. The interface depth is recovered at $\widehat d=17.99\,\mathrm{mm}$, which differs from $d^\star=18\,\mathrm{mm}$ by $0.01\,\mathrm{mm}$, corresponding to a relative error of approximately $0.056\%$.
 
\begin{figure}[H]
    \centering
    \includegraphics[width=0.9\textwidth]{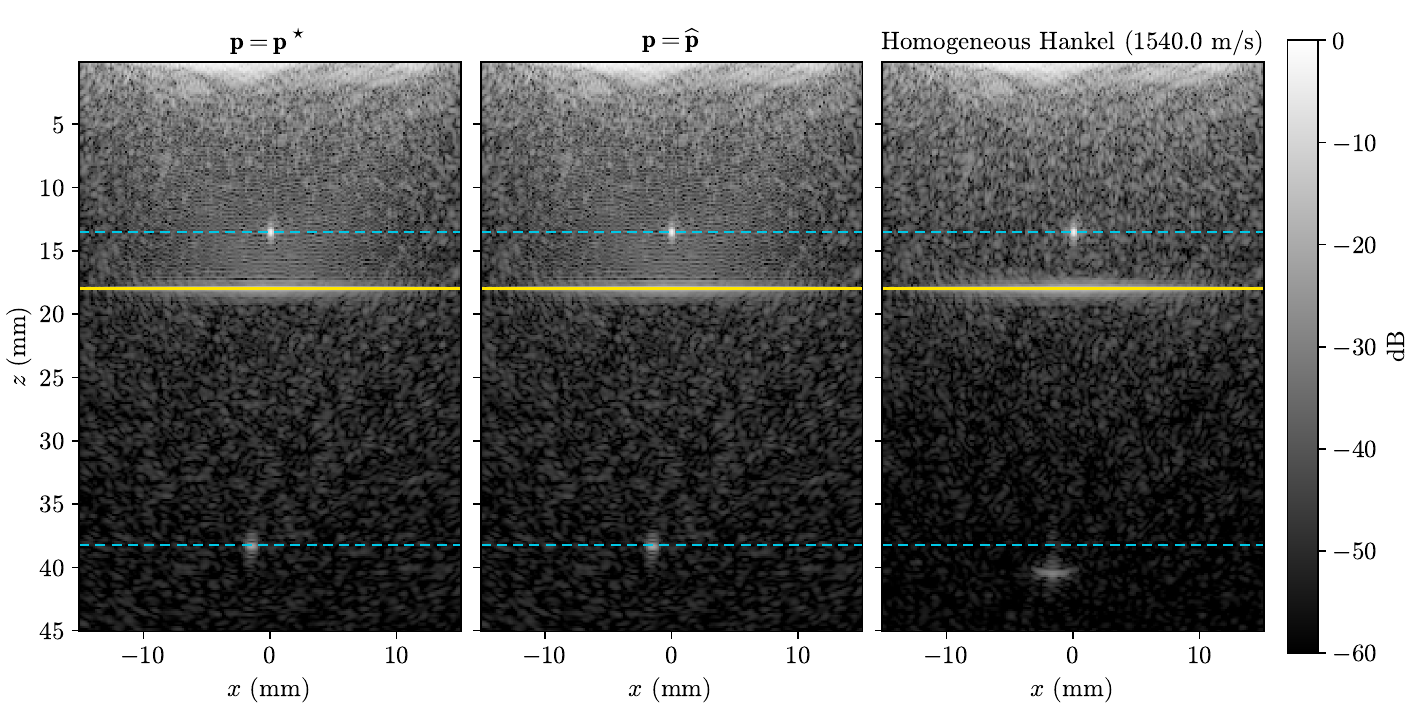}
    \caption{Images (dB) of the simulated medium, with a common normalization. Left: layered backpropagation
    $\mathcal I_{G^{\mathbf p^\star}}$ with the true parameters $\mathbf p^\star$. Middle: layered backpropagation $\mathcal I_{G^{\widehat{\mathbf p}}}$ with the estimated parameters $\widehat{\mathbf p}=(\widehat c_1,\widehat c_2,\widehat d)=(1539.70~\mathrm{m/s},\,1394.22~\mathrm{m/s},\,17.99~\mathrm{mm})$. Right: free-space
    backpropagation $\mathcal I_{\Gamma^k}$ with $c=1540$~m/s. Dashed lines: true
    depths of the two reflectors; solid line: true interface.}
    \label{fig:hankel-vs-layered}
\end{figure}

\begin{remark}[Free-space versus layered backpropagation]\label{rem:hankel-image}
Free-space backpropagation at speed $c$ is layered backpropagation with $c_1=c_2=c$.
By Theorem~\ref{thm:interface} and Corollary~\ref{cor:mapping}, with $c=c_1^\star$ the
interface and the first layer are reconstructed at their true positions, whereas a
point $\mathbf y\in D_2$ is reconstructed at depth
$c_1^\star T_{\mathbf p^\star}(y^\shortparallel)$, that is, too deep by
\[
(y^\shortparallel-d^\star)\Bigl(\frac{c_1^\star}{c_2^\star}-1\Bigr),
\]
and its image is defocused. In Figure~\ref{fig:hankel-vs-layered}, the reflector at
$(-1.5,38.25)$~mm is focused at its true position with the two-layer Green function.
With the free-space one, it appears $2.25$~mm too deep, in agreement with the value $2.16$~mm given by the formula above, and it is laterally spread, with a peak amplitude about $8.5$~dB lower.
The reflector at $(0,13.5)$~mm and the interface are not displaced.
With the estimated parameters $\widehat{\mathbf p}$ obtained below (Figure~\ref{fig:hankel-vs-layered}, middle), the image is almost indistinguishable from the one obtained with $\mathbf p^\star$. By Corollary~\ref{cor:mapping}, the deep reflector is mapped to $\varphi_{\widehat{\mathbf p}}(\mathbf y)\simeq(-1.50,38.29)$~mm, i.e.\ a displacement of about $0.04$~mm, well below the size of the focal spot. In the image, its maximum lies within one pixel ($0.15$~mm) of the true position, and its peak amplitude is only about $0.5$~dB lower than with $\mathbf p^\star$. The errors on $\widehat{\mathbf p}$ therefore have no visible effect on the reconstructed image.
\end{remark}
\paragraph{Second step: estimate the speed of sound in the second layer.} Once the first-layer speed and the interface position have been estimated, we use the imaging functional $\mathcal I _{G^{(\widehat c_1,c_2,\widehat d)}}$, built with the two-layer Green's function, to estimate the effective sound speed $c_2^\star$ in the second layer.
\begin{remark}[Numerical implementation of the two layers Green's function]
The spectral integrals appearing in \eqref{eq:defgreentwolayers} are highly
oscillatory, slowly decaying, and contain singularities associated with
the vertical wavenumbers. To obtain a stable and efficient numerical
evaluation, we follow the method described in the second chapter of
\cite{arancibiaWindowedIntegralEquation}. Similar spectral
representations can be derived for Green's functions in multilayered
media with an arbitrary number of layers.
\end{remark}
\begin{remark}[High-frequency approximation]\label{rem:HF}
For $k|\mathbf r|\gg1$, the free-space Green function satisfies
\[
\Gamma^{k}(\mathbf r)=\frac{i}{4}H_0^{(1)}(k|\mathbf r|)
\simeq\frac{e^{i\pi/4}}{\sqrt{8\pi k|\mathbf r|}}\,e^{ik|\mathbf r|},
\]
see~\cite[\S10.17]{DLMF}. Applying the stationary phase method to the transmitted
branch of~\eqref{eq:defgreentwolayers} gives the analogous approximation of the
two-layer Green function~\cite{Brekhovskikh1980}: for $\mathbf x_r=(x_r,0)\in\mathcal P$
and $\mathbf y'=(x',z')$ with $z'>d$,
\begin{equation}
G^{\mathbf p}(\mathbf y',\mathbf x_r;\omega)\simeq
\frac{e^{i\pi/4}
\exp\!\left[i\left(d k_1^2/\zeta_1+(z'-d)k_2^2/\zeta_2\right)\right]}
{(\zeta_1+\zeta_2)
\sqrt{2\pi\left(d k_1^2/\zeta_1^3+(z'-d)k_2^2/\zeta_2^3\right)}},
\label{eq:trans}
\end{equation}
where $\zeta_j=\zeta_j(\xi_s,\omega)$ is evaluated at the stationary point $\xi_s$,
the solution of $\xi_s\bigl(d/\zeta_1+(z'-d)/\zeta_2\bigr)=|x'-x_r|$, which is Snell's
law along the refracted ray from $\mathbf x_r$ to $\mathbf y'$.
We compared the estimator of Step~2 computed with~\eqref{eq:trans} and with the exact
Green function~\eqref{eq:defgreentwolayers}, evaluated as in
\cite{arancibiaWindowedIntegralEquation}: both give the same estimate of $c_2^\star$.
Since the exact evaluation is much more expensive, the results below are computed
with the approximation.
\end{remark}
 
In the present experiment, the criterion is evaluated using $625$ sampling points in the speckle region associated with $D_{2,\delta}^{\mathbf p}(\mathbf y_2)$ and $200$ supposed values of the sound speed.
As shown in Figure~\ref{fig:step2}, the maximum is attained at $\widehat c_2\simeq 1394.2211\,\mathrm{m/s}$, compared with $c_2^\star=1391.4\,\mathrm{m/s}$. The absolute error is approximately $2.82\,\mathrm{m/s}$ and the relative error is approximately $0.203\%$.
 
These numerical results show that the proposed sequential strategy is able to recover the two effective sound speeds and the interface position in a realistic heterogeneous medium.
All three estimates are well within the accuracy of $1\%$ required for quantitative speed of sound measurements~\cite{Robinson1991}.
\begin{remark}[Comparison with the theoretical focusing profiles]
In Figure~\ref{fig:step1} (top),the numerical interface criterion $J_1$ and the theoretical profile
$\lvert\mathcal G_\Sigma\rvert$ attain their maxima close to the true value
$c_1^\star=1540\,\mathrm{m/s}$. The numerical main lobe is slightly broader than
the theoretical one. Away from the main lobe, however, they differ more
noticeably.
 
In Figure~\ref{fig:step2}, the theoretical profile $\lvert\mathcal G\rvert^4$
and the numerical speckle criterion attain their maxima near the true value
$c_2^\star=1391.4\,\mathrm{m/s}$. The two profiles therefore provide almost the same
estimate of the maximizing speed. Their widths are nevertheless different:
the numerical criterion is broader than the theoretical profile.
\end{remark}

\begin{figure}[H]
    \centering
    \includegraphics[width=0.52\textwidth]{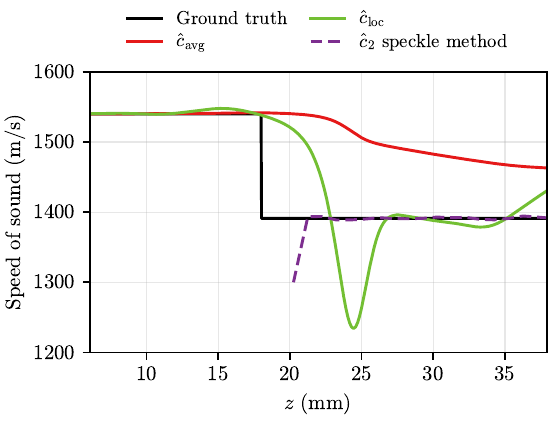}
    \caption{Axial profiles. $\hat c_{\mathrm{avg}}$ and $\hat c_{\mathrm{loc}}$:
    integrated and local speeds obtained as in~\cite{bureauMultiDimensionalAnalysisReflection2023}, averaged
    over $|x|\le10$~mm. $\hat c_2$: Step~2 with the compensated
    criterion, averaged over $x\in\{-6,0,6\}$~mm.}
    \label{fig:comparison}
\end{figure}

\begin{remark}[Comparison with integrated speed-of-sound tomography]\label{rem:bureau}
In~\cite{bureau2024reflection,bureauMultiDimensionalAnalysisReflection2023}, a homogeneous
focusing criterion gives an integrated speed $\hat c_{\mathrm{int}}$ at every pixel,
and a local speed is obtained by numerical differentiation of the first-order
eikonal relation $z/c_{\mathrm{int}}(z)=\int_0^z dz'/c_{\mathrm{loc}}(z')$, after a
smoothing of $\hat c_{\mathrm{int}}$. We applied this
procedure to the same data, with the parameters of~\cite[Tab.~6.1]{bureauMultiDimensionalAnalysisReflection2023}.
Although averaged over the whole lateral extent, the resulting local profile
(Figure~\ref{fig:comparison}) spreads the interface over about $9$~mm, undershoots
to about $1235$~m/s and drifts to about $1430$~m/s at the bottom of the image.
The estimate of Step~2, computed independently at each depth on three columns
only and without regularization, stays within about $5$~m/s of $c_2^\star$ for
$y^\shortparallel\ge21$~mm. This stability has two sources: refraction and
transmission at the interface are built into $G^{\mathbf p}$, and $c_2$ is estimated
directly instead of being differentiated from an integrated quantity. The price is the a priori knowledge that the medium has two layers.
\end{remark}
\newpage

\printbibliography
 
\begin{appendices}

\section{Proof of Theorem~\ref{thm:interface}}\label{app:proofinterface}
 
\begin{proof}
We start by recalling the definition of the interface contribution of the free-space imaging functional:
\[
\mathcal I _{\Sigma,\Gamma^k}(\mathbf y')
=\int_{\mathcal P\times\mathcal P\times\mathcal{BW}}\overline{M_{\Sigma}^{\star}(\mathbf x_r,\mathbf x_e;\omega)}\,\Gamma^{k}(\mathbf y',\mathbf x_e;\omega)\,\Gamma^{k}(\mathbf y',\mathbf x_r;\omega)\,d\mathbf x_e\,d\mathbf x_r\,d\omega .
\]
 
Substituting the spectral representations of the reflection matrix and the free-space Green's functions, we obtain
\[
\begin{aligned}
\mathcal I _{\Sigma,\Gamma^k}(\mathbf y')
=
&\frac{1}{64\pi^3}\int_{\mathcal{BW}}\iiint_{\mathbb R^3}\frac{\overline{R_{12}^\star(\xi'',\omega)}}{\overline{\gamma_1^\star(\xi'',\omega)}}\frac{1}{\gamma_0(\xi,\omega)}\frac{1}{\gamma_0(\xi',\omega)}
e^{i(\xi+\xi')x'}
e^{i\zeta_0(\xi,\omega)z'}
e^{i\zeta_0(\xi',\omega)z'}
e^{-i2\zeta_1^\star(\xi'',\omega)d^\star}\\
&\quad\times
\left(\int_{\mathcal P}e^{-i(\xi+\xi'')x_e}\,dx_e\right)\left(\int_{\mathcal P}e^{-i(\xi'-\xi'')x_r}\,dx_r\right)\,d\xi\,d\xi'\,d\xi''\,d\omega .
\end{aligned}
\]
 
where
\[
\gamma_0(\xi,\omega)=-i\zeta_0(\xi,\omega), \qquad \zeta_0(\xi,\omega) = \sqrt{\frac{\omega^2}{c^2}-\xi^2}\quad \text{and}\quad\gamma_1^\star(\xi'',\omega)=-i\zeta_1^\star(\xi'',\omega),\qquad\zeta_1^\star(\xi'',\omega)=\sqrt{\frac{\omega^2}{(c_1^\star)^2}-(\xi'')^2}.
\]

In the paraxial regime of Definition~\ref{def:paraxial}, we obtain
\[
\begin{aligned}
\mathcal I_{\Sigma,\Gamma^{k_0}}(\mathbf y')&=\frac{i\,\eta^{3/2}}{64\pi^3}\frac{c_2^\star-c_1^\star}{c_1^\star+c_2^\star}\int_{\tilde{\mathcal{BW}}}e^{\,i\frac{2\tilde{\omega}}{\eta}\left(\frac{(y')^\shortparallel}{c}-\frac{d^\star}{c_1^\star}\right)}\\
&\times
\int_{\tilde{\mathcal P}}\int_{\tilde{\mathcal P}}\iiint_{\mathbb R^3}e^{\,i\tilde{\omega}\left[\frac{(y')^\perp-x_e^\perp}{c}\widetilde\xi-\frac{(y')^\shortparallel}{2c}\widetilde\xi^{\,2}\right]} e^{\,i\tilde{\omega}\left[\frac{(y')^\perp-x_r^\perp}{c}\widetilde\xi'-\frac{(y')^\shortparallel}{2c}\widetilde\xi'^{\,2}\right]}e^{\,i\tilde{\omega} \left[\frac{x_r^\perp-x_e^\perp}{c_1^\star}\widetilde\xi'' +\frac{d^\star}{c_1^\star}\widetilde\xi''^{\,2}\right]} \,d\widetilde\xi\,d\widetilde\xi'\,d\widetilde\xi''\,dx_e^\perp\,dx_r^\perp\,d\tilde{\omega}+\mathcal O(\eta^{5/2}) .
\end{aligned}
\]
 
We now compute the three Gaussian integrals. Completing the square in $\widetilde\xi$, we obtain
\[
\int_{\mathbb R}e^{\,i\tilde{\omega}\left[\frac{(y')^\perp-x_e^\perp}{c}\widetilde\xi-\frac{(y')^\shortparallel}{2c}\widetilde\xi^{\,2}\right]}\,d\widetilde\xi
=
\sqrt{\frac{2\pi c}{\tilde{\omega} (y')^\shortparallel}}e^{-i\pi/4}e^{\,i\tilde{\omega}\frac{\bigl((y')^\perp-x_e^\perp\bigr)^2}{2c (y')^\shortparallel}},
\qquad
\int_{\mathbb R}e^{\,i\tilde{\omega}\left[\frac{x_r^\perp-x_e^\perp}{c_1^\star}\widetilde\xi''+\frac{d^\star}{c_1^\star}\widetilde\xi''^{\,2}\right]}\,d\widetilde\xi''=\sqrt{\frac{\pi c_1^\star}{\tilde{\omega} d^\star}}e^{i\pi/4}e^{-\,i\tilde{\omega}\frac{(x_r^\perp-x_e^\perp)^2}{4d^\star c_1^\star}} .
\]
 
Therefore,
\[
\begin{aligned}
\mathcal I _{\Sigma,\Gamma^k}(\mathbf y')
=
&
\frac{\eta^{3/2}}{32\pi^2}\frac{c_2^\star-c_1^\star}{c_1^\star+c_2^\star}\frac{c}{(y')^\shortparallel}\sqrt{\frac{\pi c_1^\star}{d^\star}}e^{i\pi/4}\int_{\tilde{\mathcal{BW}}}e^{\,i\frac{2\tilde{\omega}}{\eta}\left(\frac{(y')^\shortparallel}{c}-\frac{d^\star}{c_1^\star}\right)}
\frac{1}{\tilde{\omega}^{3/2}}\\
&\quad\times\int_{\tilde{\mathcal P}}\int_{\tilde{\mathcal P}}e^{\,i\tilde{\omega}\frac{\bigl((y')^\perp-x_e^\perp\bigr)^2}{2c (y')^\shortparallel}}e^{\,i\tilde{\omega}\frac{\bigl((y')^\perp-x_r^\perp\bigr)^2}{2c (y')^\shortparallel}}e^{-\,i\tilde{\omega}\frac{(x_r^\perp-x_e^\perp)^2}{4d^\star c_1^\star}}\,dx_e^\perp\,dx_r^\perp\,d\tilde{\omega}+\mathcal O(\eta^{5/2}) .
\end{aligned}
\]
 
After the change of variables $x_e^\perp=\widetilde Ls,\,x_r^\perp=\widetilde Lt,\,(s,t)\in[-1,1]^2,$ we finally obtain
\[
\begin{aligned}
\mathcal I _{\Sigma,\Gamma^k}(\mathbf y')
=
&\frac{\eta^{3/2}\tilde{L}^2}{32\pi^2}\frac{c_2^\star-c_1^\star}{c_1^\star+c_2^\star}\frac{c}{(y')^\shortparallel}\sqrt{\frac{\pi c_1^\star}{d^\star}}e^{i\pi/4}\int_{\tilde{\mathcal{BW}}}e^{\,i\frac{2\tilde{\omega}}{\eta}\left(\frac{(y')^\shortparallel}{c}-\frac{d^\star}{c_1^\star}\right)}e^{\,i\tilde{\omega}\frac{\bigl((y')^\perp\bigr)^2}{c (y')^\shortparallel}}\frac{1}{\tilde{\omega}^{3/2}}\\
&\quad\times\mathcal G_{\Sigma}\!\left(\tilde{L}\tilde{\omega}\frac{(y')^\perp}{c (y')^\shortparallel},\,\tilde{L}^2\tilde{\omega}\left(\frac{1}{2c (y')^\shortparallel}-\frac{1}{4d^\star c_1^\star}\right),\,\tilde{L}^2\frac{\tilde{\omega}}{2d^\star c_1^\star}\right)\,d\tilde{\omega}+\mathcal O(\eta^{5/2}),
\end{aligned}
\]
where
\[
\mathcal G_{\Sigma}(u,v,w):=\int_{-1}^{1}\int_{-1}^{1}e^{-iu(s+t)}e^{iv(s^2+t^2)}e^{iwst}\,ds\,dt .
\]
 
This is the announced leading-order paraxial expression.
 
\end{proof}
 
\section{Proof of Proposition~\ref{prop:focusing_c1}}\label{app:proof-focusing_c1}

\begin{proof}
We study $\mathcal G_\Sigma(u,v,w)$ defined in Theorem~\ref{thm:interface}.
At $\mathbf y'=(0,cT_\Sigma)$, the fast phase
$\frac{2\omega}{\eta}\bigl(\frac{(y')^\shortparallel}{c}-T_\Sigma\bigr)$ vanishes, $u=0$,
and the amplitude factor $c/(\omega (y')^\shortparallel)=1/(\omega T_\Sigma)$ does not
depend on $c$. Moreover, since $d^\star=c_1^\star T_\Sigma$,
\[
 v-\frac w2
 =\frac{\tilde L^2\omega}{2c^2T_\Sigma}-\frac{\tilde L^2\omega}{2d^\star c_1^\star}
 =\frac{\tilde L^2\omega}{2d^\star c_1^\star}
   \left[\frac{d^\star c_1^\star}{c^2T_\Sigma}-1\right]
 =\frac{\tilde L^2\omega}{2d^\star c_1^\star}
   \left[\left(\frac{c_1^\star}{c}\right)^2-1\right].
\]
Thus $v=w/2$ precisely when $c=c_1^\star$, at every frequency in the band. To see
whether this speed gives a maximum, we expand the response around $v=w/2$.
 
With $p=s+t$ and $q=s-t$, the aperture integral becomes
\[
 \mathcal G_\Sigma(0,v,w)
 =\frac12\int_{|p|+|q|\le2}
 e^{\frac i2(v+w/2)p^2}\,e^{\frac i2(v-w/2)q^2}\,\mathrm dp\,\mathrm dq.
\]
At $v=w/2$ the phase is independent of $q$. For $w\gg1$ and $|v-w/2|$ bounded,
$v+w/2=w+O(1)$. Stationary phase in $p$ at $p=0$ therefore gives
\[
 \mathcal G_\Sigma(0,v,w)
 =2e^{i\pi/4}\sqrt{\frac{2\pi}{w}}\,
   \frac14\int_{-2}^{2}e^{\frac i2(v-w/2)q^2}\,\mathrm dq+O(w^{-1}).
\]
Expanding the exponential and integrating term by term yields
\[
 \frac14\int_{-2}^{2}e^{\frac i2(v-w/2)q^2}\,\mathrm dq
 =1+\frac{2i}{3}\left(v-\frac w2\right)
    -\frac25\left(v-\frac w2\right)^2
    +O\!\left(\left|v-\frac w2\right|^3\right).
\]
Its squared modulus is even in $v-w/2$, so
\[
 \left|\frac14\int_{-2}^{2}e^{\frac i2(v-w/2)q^2}\,\mathrm dq\right|^2
 =1-\frac{16}{45}\left(v-\frac w2\right)^2
    +O\!\left(\left|v-\frac w2\right|^4\right).
\]
The negative quadratic term gives a strict local maximum at $v=w/2$. There the
aperture average equals $1$ at every frequency. Away from $v=w/2$ its modulus is
strictly less than $1$, since the phase varies with $q$. The leading contributions
at $c=c_1^\star$ thus have the same phase $e^{i\pi/4}$ throughout the band. Since the
frequency weight $\omega^{-3/2}$ is positive, the triangle inequality shows that the
leading on-axis focal profile is maximized at $c=c_1^\star$ after integration over
the full band. Finally, $d^\star=c_1^\star T_\Sigma$ by definition of $T_\Sigma$. In the
narrow band $[\omega_c-B_p,\omega_c+B_p]$, with $B_p\ll\omega_c$, all frequencies are of
order $\omega_c$, which gives the characteristic relative width
\[
 \frac{\Delta c_1}{c_1^\star}
 \sim \frac{d^\star c_1^\star}{\tilde L^2\omega_c}.
\]
\end{proof}
 
\section{Proof of Theorem~\ref{thm:psf-D2}}\label{app:proofpsf}
 
\begin{proof}
We start from the definition of the layered point-spread function:
\begin{equation}
\label{eq:layered-psf-infinite-definition}
F_{G^{\mathbf p}}(\mathbf y',\mathbf y)
=\int_{\mathcal{BW}}\omega^2
\left(\int_{\mathcal P}G^{\mathbf p}(\mathbf y',\mathbf x;\omega)
\overline{G^{\mathbf p^\star}(\mathbf y,\mathbf x;\omega)}
\,d\mathbf x\right)^2d\omega.
\end{equation}
 
Let $\mathbf x=(x_{r},0)\in\mathcal P$ be a point on the probe,
and let $\mathbf y=(x,z)\in D_2$ and $\mathbf y'=(x',z')\in D_2'$.
The relevant branch of the two-layer Green function is the transmitted
branch, which gives
\[
G^{\mathbf p}(\mathbf y',\mathbf x;\omega)
=\frac{1}{4\pi}\int_{\mathbb R}
\frac{T_{12}(\xi,\omega)}{\gamma_1(\xi,\omega)}
 e^{i\xi(x'-x_{r})}
 e^{i\zeta_2(\xi,\omega)(z'-d)}
 e^{i\zeta_1(\xi,\omega)d}\,d\xi,
\]
and
\[
\overline{G^{\mathbf p^\star}(\mathbf y,\mathbf x;\omega)}
=\frac{1}{4\pi}\int_{\mathbb R}
\frac{\overline{T_{12}^\star(\xi',\omega)}}
{\overline{\gamma_1^\star(\xi',\omega)}}
 e^{-i\xi'(x-x_{r})}
 e^{-i\zeta_2^\star(\xi',\omega)(z-d^\star)}
 e^{-i\zeta_1^\star(\xi',\omega)d^\star}\,d\xi'.
\]
Substituting these expressions into the integral over $\mathcal P$,
we obtain, for each frequency $\omega\in\mathcal{BW}$,
\[
\begin{aligned}
\int_{\mathcal P}
G^{\mathbf p}(\mathbf y',\mathbf x;\omega)
\overline{G^{\mathbf p^\star}(\mathbf y,\mathbf x;\omega)}
\,dx_{r}=\frac{1}{16\pi^2}\iint_{\mathbb R^2}
\frac{T_{12}(\xi,\omega)}{\gamma_1(\xi,\omega)}
\frac{\overline{T_{12}^\star(\xi',\omega)}}
{\overline{\gamma_1^\star(\xi',\omega)}}
 e^{i\xi x'}e^{-i\xi'x}
 e^{i\Theta_{\mathbf p}(\xi;z')}
 e^{-i\Theta_{\mathbf p^\star}(\xi';z)}\left(\int_{\mathcal P}e^{-i(\xi-\xi')x_{r}}
\,dx_{r}\right)\,d\xi\,d\xi',
\end{aligned}
\]
where
\[
\Theta_{\mathbf p}(\xi;z'):=\zeta_2(\xi,\omega)(z'-d)+\zeta_1(\xi,\omega)d \; \text{  and  } \; 
\Theta_{\mathbf p^\star}(\xi';z) :=\zeta_2^\star(\xi',\omega)(z-d^\star)+\zeta_1^\star(\xi',\omega)d^\star.
\]
In the paraxial regime of
Definition~\ref{def:paraxial}, we obtain
\[
\begin{aligned}
\Theta_{\mathbf p}(\xi;(y')^\shortparallel)
&=\frac{\tilde{\omega}}{\eta}T_{\mathbf p}((y')^\shortparallel)
-\frac{\tilde{\omega}}{2}
\left(\frac{(y')^\shortparallel-d}{c_2}+\frac{dc_1}{c_2^2}\right)
\widetilde\xi^{\,2}+\mathcal O(\eta)=\frac{\tilde{\omega}}{\eta}T_{\mathbf p}((y')^\shortparallel)
-\frac{\tilde{\omega}}{2}\tau_{\mathbf p}((y')^\shortparallel)
\widetilde\xi^{\,2}+\mathcal O(\eta),
\end{aligned}
\]
where $T_{\mathbf p}$ is the reconstructed time of flight defined in
\eqref{eq:timeoffligth}. Similarly,
\[
\Theta_{\mathbf p^\star}(\xi';y^\shortparallel)
=\frac{\tilde{\omega}}{\eta}T_{\mathbf p^\star}(y^\shortparallel)
-\frac{\tilde{\omega}}{2}\tau_{\mathbf p^\star}(y^\shortparallel)
\widetilde\xi'^{\,2}+\mathcal O(\eta).
\]
In this regime, where $\xi/k_1(\omega)=\mathcal O(\sqrt\eta)$,
the ratio of the transmission coefficient and the vertical wavenumber
can be replaced by its leading-order value,
\[
\frac{T_{12}(\xi,\omega)}{\gamma_1(\xi,\omega)}
\simeq2i\eta\frac{c_1c_2}{(c_1+c_2)\tilde{\omega}},
\]
and similarly for
$\overline{T_{12}^\star(\xi',\omega)}/
\overline{\gamma_1^\star(\xi',\omega)}$.
The integral over the probe becomes
\[
\begin{aligned}
\int_{\mathcal P}G^{\mathbf p}\,
\overline{G^{\mathbf p^\star}}\,d\mathbf x
={}&\frac{\eta^{3/2}}{4\pi^2}
\frac{c_1c_2}{c_1+c_2}
\frac{c_1^\star c_2^\star}{c_1^\star+c_2^\star}
\frac{1}{c_2c_2^\star}
 e^{i\frac{\tilde{\omega}}{\eta}
 (T_{\mathbf p}((y')^\shortparallel)
 -T_{\mathbf p^\star}(y^\shortparallel))}
\\
&\times\int_{\tilde{\mathcal P}}\iint_{\mathbb R^2}
 e^{i\tilde{\omega}\left[
 \frac{(y')^\perp-x^\perp}{c_2}\widetilde\xi
 -\frac{\tau_{\mathbf p}((y')^\shortparallel)}{2}
 \widetilde\xi^{\,2}\right]}
 e^{-i\tilde{\omega}\left[
 \frac{y^\perp-x^\perp}{c_2^\star}\widetilde\xi'
 -\frac{\tau_{\mathbf p^\star}(y^\shortparallel)}{2}
 \widetilde\xi'^{\,2}\right]}
\,d\widetilde\xi\,d\widetilde\xi'\,dx^\perp+\mathcal O(\eta^{5/2}).
\end{aligned}
\]
The two Gaussian integrals can be computed explicitly. Introducing
\[
\mathcal G_{\mathbb R}(u,v)
:=\int_{\mathbb R}e^{ius+ivs^2}\,ds,\qquad
\mathcal G_{\mathbb R}(0,v)
=\sqrt{\frac{\pi}{|v|}}e^{i\frac{\pi}{4}\operatorname{sgn}(v)},
\]
we get
\[
\begin{aligned}
&\int_{\mathbb R}e^{i\tilde{\omega}\left[
\frac{(y')^\perp-x^\perp}{c_2}\widetilde\xi
-\frac{\tau_{\mathbf p}((y')^\shortparallel)}{2}
\widetilde\xi^{\,2}\right]}\,d\widetilde\xi=
 e^{i\tilde{\omega}\frac{((y')^\perp-x^\perp)^2}
 {2\tau_{\mathbf p}((y')^\shortparallel)c_2^2}}
 \mathcal G_{\mathbb R}\!\left(
 0,-\frac{\tilde{\omega}\tau_{\mathbf p}((y')^\shortparallel)}{2}\right),
\end{aligned}
\]
and
\[
\begin{aligned}
&\int_{\mathbb R}e^{-i\tilde{\omega}\left[
\frac{y^\perp-x^\perp}{c_2^\star}\widetilde\xi'
-\frac{\tau_{\mathbf p^\star}(y^\shortparallel)}{2}
\widetilde\xi'^{\,2}\right]}\,d\widetilde\xi'=
 e^{-i\tilde{\omega}\frac{(y^\perp-x^\perp)^2}
 {2\tau_{\mathbf p^\star}(y^\shortparallel)(c_2^\star)^2}}
 \mathcal G_{\mathbb R}\!\left(
 0,\frac{\tilde{\omega}\tau_{\mathbf p^\star}(y^\shortparallel)}{2}\right).
\end{aligned}
\]
After the change of variables $x^\perp=\widetilde Ls$, $s\in[-1,1]$, with
\[
u=\tilde{\omega} \tilde{L}\left[
\frac{y^\perp}{\tau_{\mathbf p^\star}(y^\shortparallel)(c_2^\star)^2}
-\frac{(y')^\perp}{\tau_{\mathbf p}((y')^\shortparallel)c_2^2}\right], \quad 
v=\frac{\tilde{\omega} \tilde{L}^2}{2}\left[
\frac{1}{\tau_{\mathbf p}((y')^\shortparallel)c_2^2}
-\frac{1}{\tau_{\mathbf p^\star}(y^\shortparallel)(c_2^\star)^2}\right],
\]
we finally obtain
\[
\begin{aligned}
\int_{\mathcal P}G^{\mathbf p}\,\overline{G^{\mathbf p^\star}}\,d\mathbf x
={}&\frac{\eta^{3/2}\tilde{L}}{2\pi}
\frac{c_1c_2}{c_1+c_2}
\frac{c_1^\star c_2^\star}{c_1^\star+c_2^\star}
\frac{1}{c_2c_2^\star}
 e^{i\frac{\tilde{\omega}}{\eta}
 (T_{\mathbf p}((y')^\shortparallel)
 -T_{\mathbf p^\star}(y^\shortparallel))} e^{\frac{i\tilde{\omega}}{2}\left(
 \frac{((y')^\perp)^2}{\tau_{\mathbf p}((y')^\shortparallel)c_2^2}
 -\frac{(y^\perp)^2}{\tau_{\mathbf p^\star}(y^\shortparallel)(c_2^\star)^2}
 \right)}
\frac{\mathcal G(u,v)}{\tilde{\omega}
\sqrt{\tau_{\mathbf p}((y')^\shortparallel)
\tau_{\mathbf p^\star}(y^\shortparallel)}}+\mathcal O(\eta^{5/2}).
\end{aligned}
\]
Inserting this expression into the definition of the PSF gives
\[
\begin{aligned}
F_{G^{\mathbf p}}(\mathbf y',\mathbf y)
={}&\frac{\tilde{L}^2}{4\pi^2}
\left(\frac{c_1c_2}{c_1+c_2}\right)^{\!2}
\left(\frac{c_1^\star c_2^\star}{c_1^\star+c_2^\star}\right)^{\!2}
\frac{1}{(c_2c_2^\star)^2}
\frac{1}{\tau_{\mathbf p}((y')^\shortparallel)
\tau_{\mathbf p^\star}(y^\shortparallel)}
\\
&\times\int_{\tilde{\mathcal{BW}}}
 e^{i\frac{2\tilde{\omega}}{\eta}
 (T_{\mathbf p}((y')^\shortparallel)
 -T_{\mathbf p^\star}(y^\shortparallel))}
 e^{i\tilde{\omega}\left(
 \frac{((y')^\perp)^2}{\tau_{\mathbf p}((y')^\shortparallel)c_2^2}
 -\frac{(y^\perp)^2}{\tau_{\mathbf p^\star}(y^\shortparallel)(c_2^\star)^2}
 \right)}\mathcal G(u,v)^2\,d\tilde{\omega}+\mathcal O(\eta).
\end{aligned}
\]
 
Here $\mathcal G$ is the finite-aperture function defined in Theorem~\ref{thm:psf-D2}.
 
It remains to identify the center of the focal spot. The stationary
phase principle applied to the integral in $\tilde{\omega}$ determines its
axial location,
\[
(y')^\shortparallel
=d+\frac{c_2}{c_2^\star}(y^\shortparallel-d^\star)
+c_2\left(\frac{d^\star}{c_1^\star}-\frac{d}{c_1}\right).
\]
This gives the longitudinal component of $\varphi_{\mathbf p}$.
In the narrowband approximation, the transverse exponential is frozen
at $\widetilde{\omega}_c$ and has unit modulus. The transverse localization is
therefore governed by the first argument of $\mathcal G$. At leading
order near the matched parameters, its modulus is maximal when
\[
\varphi_{\mathbf p}(\mathbf y)^\perp
=y^\perp\frac{dc_1+c_2(\varphi_{\mathbf p}(\mathbf y)^\shortparallel-d)}
{d^\star c_1^\star+c_2^\star(y^\shortparallel-d^\star)}.
\]
\end{proof}

\end{appendices}

\end{document}